\pdfoutput=1 

\documentclass[11pt]{amsart}

\usepackage{amssymb,amsthm,enumitem,colonequals,tikz-cd,microtype}

\usepackage[osf]{Baskervaldx}
\usepackage[baskervaldx]{newtxmath}
\usepackage[cal=boondoxo]{mathalfa} 

\usepackage[top=3.75cm, bottom=3cm, left=3.5cm, right=3.5cm]{geometry}

\usepackage{xcolor}
\colorlet{darkblue}{blue!55!black}
\colorlet{darkcyan}{cyan!50!black}
\colorlet{darkgreen}{green!60!black}

\PassOptionsToPackage{hyphens}{url}
\usepackage{hyperref}
\hypersetup{
colorlinks=true,
linkcolor=darkblue,
urlcolor=darkcyan,
citecolor=darkgreen,
}

\def\eqref#1{\textcolor{darkblue}{(\ref{#1})}}

\usepackage[nameinlink]{cleveref}
\Crefformat{section}{#2\S#1#3}
\Crefmultiformat{section}{#2\S\S#1#3}{ and~#2#1#3}{, #2#1#3}{, and~#2#1#3}

\usepackage[pagewise]{lineno}
\let\oldequation\equation
\let\oldendequation\endequation
\renewenvironment{equation}{\linenomathNonumbers\oldequation}{\oldendequation\endlinenomath}
\expandafter\let\expandafter\oldequationstar\csname equation*\endcsname
\expandafter\let\expandafter\oldendequationstar\csname endequation*\endcsname
\renewenvironment{equation*}{\linenomathNonumbers\oldequationstar}{\oldendequationstar\endlinenomath}
\let\oldalign\align
\let\oldendalign\endalign
\renewenvironment{align}{\linenomathNonumbers\oldalign}{\oldendalign\endlinenomath}
\expandafter\let\expandafter\oldalignstar\csname align*\endcsname
\expandafter\let\expandafter\oldendalignstar\csname endalign*\endcsname
\renewenvironment{align*}{\linenomathNonumbers\oldalignstar}{\oldendalignstar\endlinenomath}

\theoremstyle{plain}
\newtheorem{theorem}{Theorem}[section]
\newtheorem{lemma}[theorem]{Lemma}
\newtheorem{corollary}[theorem]{Corollary}
\newtheorem{proposition}[theorem]{Proposition}

\theoremstyle{definition}

\newtheorem{remark}[theorem]{Remark}

\newtheorem{notation}[theorem]{Notation}

\newtheorem{question}[theorem]{Question}
\newtheorem{remark-definition}[theorem]{Remark/Definition}

\newtheorem*{ack}{Acknowledgments}

\AddToHook{env/conjecture/begin}{\crefalias{theorem}{conjecture}}
\AddToHook{env/lemma/begin}{\crefalias{theorem}{lemma}}
\AddToHook{env/corollary/begin}{\crefalias{theorem}{corollary}}
\AddToHook{env/proposition/begin}{\crefalias{theorem}{proposition}}
\AddToHook{env/definition/begin}{\crefalias{theorem}{definition}}
\AddToHook{env/remark/begin}{\crefalias{theorem}{remark}}
\AddToHook{env/setup/begin}{\crefalias{theorem}{setup}}
\AddToHook{env/example/begin}{\crefalias{theorem}{example}}
\AddToHook{env/conjecture/begin}{\crefalias{theorem}{conjecture}}
\AddToHook{env/notation/begin}{\crefalias{theorem}{notation}}
\AddToHook{env/reminder/begin}{\crefalias{theorem}{reminder}}
\AddToHook{env/question/begin}{\crefalias{theorem}{question}}
\AddToHook{env/remark-definition/begin}{\crefalias{theorem}{remark-definition}}

\numberwithin{equation}{section}
\numberwithin{theorem}{section}

\title[Local complete intersections are derived invariant]{Local complete intersections are derived invariant}

\author[P.~Lank]{Pat Lank}
\address{P.~Lank,
Dipartimento di Matematica `F. Enriques', Universit\`{a} degli Studi di Milano, Via Cesare
Saldini 50, 20133 Milano, Italy}
\email{lankp.math@gmail.com}



\begin{document}

\begin{abstract}
	We globalize Gulliksen's and Benson--Greenlees' growth-theoretic characterization for complete intersection local rings.
	This allows us to prove that local complete intersection singularities are invariant for proper Fourier--Mukai partners over a field.
	In the relative case, syntomicity is preserved.
\end{abstract}

\maketitle

\tableofcontents

\section{Introduction}
\label{sec:intro}
\subsection{Motivation}
\label{sec:intro_motivation}
It is classical that Fourier--Mukai partnership need not imply that two schemes share the same geometric properties.
For instance, birationality need not hold \cite{Mukai:1981,Mukai:1987,Orlov:1997,Orlov:2002,Bridgeland:2001}.
Nonetheless, various singularities are known to be derived invariant.
This includes smoothness, Gorensteinness, Cohen--Macaulayness, and their relative analogs \cite{Ruiperez/Hernandez/Martin/SanchodeSalas:2009,GuisadoVillaalgordo/Lank:2026,Lank:2027,GuisadoVillaalgordo/Lank:2026b}.

A natural next class is that of local complete intersections.
These lie strictly between regular and Gorenstein singularities.
They are a central object of commutative algebra.
Their homological theory is largely understood from the cohomology operators of Gulliksen and Eisenbud \cite{Gulliksen:1974,Eisenbud:1980,Avramov:1998}.

This class of singularities has recently drawn much attention in refinements of rational and Du Bois singularities.
Indeed, higher analogs of these singularities were developed for local complete intersections \cite{Friedman/Laza:2024,Mustata/Popa:2025}.
Moreover, these singularities are relevant in the study of $K$-theoretic implications of Hodge theory \cite{Popa/Shen:2024,Shen:2026,Burke/Popa/Shen:2026}.

These singularities also occur among Fourier--Mukai partners.
For instance, the fine compactified Jacobians of a reduced projective curve with planar singularities are birational Calabi--Yau varieties with local complete intersection singularities.
In fact, they are Fourier--Mukai partners \cite{Melo/Rapagnetta/Viviani:2019}.

We consider the following question.

\begin{question}
	\label{q:lci}
	Is being a local complete intersection preserved under Fourier--Mukai partnerships between proper schemes over a field?
\end{question}

Let $k$ be a field.
Suppose $Y_1$ and $Y_2$ are proper schemes over $k$.
For $E\in D^b_{\operatorname{coh}}(Y_1\times_kY_2)$, write $\Phi_E$ for the
\textbf{integral transform with kernel} $E$.
See \Cref{sec:prelim_integral_transforms}.
We call $Y_1$ and $Y_2$ \textbf{Fourier--Mukai partners} if, for such an
$E$, the functor $\Phi_E$ restricts to an equivalence
\begin{displaymath}
	\Phi_E\colon D^b_{\operatorname{coh}}(Y_1)
	\to D^b_{\operatorname{coh}}(Y_2).
\end{displaymath}
Our main result answers \Cref{q:lci} positively.

\subsection{Background}
\label{sec:intro_background}
A difficulty in \Cref{q:lci} is that a Fourier--Mukai partnership need not respect points.
For example, Mukai's equivalence sends skyscraper sheaves to line bundles \cite{Mukai:1981}.
Hence, there is no direct comparison of local rings which detects complete intersections.
Consequently, we need a new characterization of these singularities.

Gulliksen's characterization of complete intersections concerns the residue field of a local ring and Betti numbers.
Pollitz lifted it to the derived category.
In particular, a Noetherian ring $R$ is locally a complete intersection if, and only if, every nonzero object of $D^b_{\operatorname{coh}}(R)$ finitely builds a nonzero perfect complex \cite[Theorem 5.4]{Pollitz:2019}.
This answered a question of Dwyer--Greenlees--Iyengar \cite{Dwyer/Greenlees/Iyengar:2006}.

Benson--Greenlees studied complete intersections from the perspective of triangulated categories.
In particular, they characterized complete intersection complete Noetherian local rings in terms of polynomial growth and central operators on their derived categories \cite[Theorem 3.3]{Benson/Greenlees:2009}.
A generalization of Gulliksen's characterization to local differential graded algebras was recently obtained by Brown--Lyle \cite{Brown/Lyle:2026}.

Global characterizations appear in \cite{Briggs/Iyengar/Letz/Pollitz:2022,Hrbek/Lank/Giovanna/Pavon:2026}.
See also \cite{Stevenson:2014a,Stevenson:2014b}.
These involve tensor actions, $t$-structures, and supports.
However, they do not apply directly to our problem.
Indeed, integral transforms need not be monoidal or compatible with supports.
In fact, if a Fourier--Mukai partnership has integral transform being monoidal on perfect complexes, then $Y_1$ and $Y_2$ are isomorphic by Balmer's reconstruction \cite[Theorem 6.3]{Balmer:2005}.
This need not always be the case \cite{Mukai:1981}.
Matsui's prime thick subcategories avoid the tensor structure \cite{Matsui:2021}, but it is not clear how to recover the local algebra data.

\subsection{Results}
\label{sec:intro_results}

Our approach is to globalize the growth-theoretic flavor of Gulliksen's and Benson--Greenlees' characterizations to proper schemes over a field.
We prove:

\begin{theorem}
	\label{thm:lci}
	Let $k$ be a field.
	Consider proper $k$-schemes $Y_1$ and $Y_2$.
	Suppose there exists an exact $k$-linear equivalence
	\begin{displaymath}
		D^b_{\operatorname{coh}}(Y_1)\to D^b_{\operatorname{coh}}(Y_2).
	\end{displaymath}
	Then $Y_1$ is a local complete intersection if, and only if, $Y_2$ is such.
\end{theorem}

In particular, this answers \Cref{q:lci} positively.
See \Cref{rmk:general}.
The essential ingredient is to characterize local complete intersection singularities by growth.
Let $R$ be a Noetherian local ring with residue field $\kappa$.
It is well-known that regularity (resp.\ Gorensteinness) of $R$ is characterized by $\operatorname{Ext}_R^n(\kappa,\kappa)\cong 0$ (resp.\ $\operatorname{Ext}_R^n(\kappa,R)\cong 0$) for $n\gg0$.

Complete intersections can be detected in a similar fashion.
By Gulliksen, $R$ is a complete intersection if, and only if, the dimensions of the $\operatorname{Ext}_R^n(\kappa,\kappa)$ grow at most polynomially.
See \Cref{lem:gulliksen}.
We prove a global version.

\begin{proposition}
	\label{prop:criterion}
	Let $X$ be a proper scheme over a field $k$.
	The following are equivalent.
	\begin{enumerate}
		\item \label{prop:criterion_lci} $X$ is a local complete intersection.
		\item \label{prop:criterion_all} For every $E\in D^b_{\operatorname{coh}}(X)$, the sequence $\{\dim_k\operatorname{Hom}(E,E[n])\}_{n\geq 0}$ has polynomial growth.
		\item \label{prop:criterion_points} For every closed point $x\in X$, with closed immersion
		$i_x\colon \operatorname{Spec}(\kappa(x))\to X$, the sequence
		\begin{displaymath}
			\dim_k\operatorname{Hom}(\mathbf{R}(i_x)_\ast\mathcal{O}_{\operatorname{Spec}(\kappa(x))},\mathbf{R}(i_x)_\ast\mathcal{O}_{\operatorname{Spec}(\kappa(x))}[n])
		\end{displaymath}
		indexed by $n\geq 0$ has polynomial growth.
	\end{enumerate}
\end{proposition}

\begin{corollary}
	\label{cor:lci_visitor}
	Let $k$ be a field.
	Consider proper $k$-schemes $Y_1$ and $Y_2$.
	Suppose there exists an exact fully faithful $k$-linear functor $D^b_{\operatorname{coh}}(Y_1)\to D^b_{\operatorname{coh}}(Y_2)$.
	If $Y_2$ is a local complete intersection, then so is $Y_1$.
\end{corollary}

\Cref{prop:criterion} yields a categorical characterization for proper schemes over a field with local complete intersection singularities.
In particular, \Cref{prop:criterion}\eqref{prop:criterion_all} involves only the graded $k$-vector spaces $\operatorname{Hom}(E,E[n])$.
It is equivalent to say that for all $E,F\in D^b_{\operatorname{coh}}(X)$, the sequence of dimensions of $\operatorname{Hom}(E,F[n])$ for $n\geq 0$ has polynomial growth.
Indeed, $\operatorname{Hom}(E,F[n])$ is a direct summand of $\operatorname{Hom}(E\oplus F,(E\oplus F)[n])$.
Hence, it is intrinsic to the $k$-linear triangulated category $D^b_{\operatorname{coh}}(X)$.

Moreover, applying the fiberwise behavior of Fourier--Mukai partnerships \cite{GuisadoVillaalgordo/Lank:2026}, the following relative version holds.

\begin{corollary}
	\label{cor:syntomic}
	Let $S$ be a Noetherian scheme.
	Consider proper flat morphisms $f_i\colon Y_i \to S$ of schemes which are Fourier--Mukai $S$-partners.
	Then $f_1$ is syntomic if, and only if, $f_2$ is such.
\end{corollary}

It seems possible to extend beyond properness, but this is not pursued.
In the enhanced setting of \cite[Theorem D]{Arikin/Gaitsgory:2015}, the characterization can be adapted if one imposes characteristic zero. 
Our work holds over a Noetherian base.
Moreover, for arbitrary relative Fourier--Mukai partnerships, adjunction data need not arise from enhancements, see \cite[Appendix C]{GuisadoVillaalgordo/Lank:2026}.

\subsection{Methodology}
\label{sec:intro_methods}
We discuss the main technical tool of this paper; namely, \Cref{prop:criterion}.
On one hand, $\eqref{prop:criterion_points} \implies \eqref{prop:criterion_lci}$ reduces to Gulliksen's result, whereas $\eqref{prop:criterion_all} \implies \eqref{prop:criterion_points}$ is straightforward.
See \Cref{lem:skyscraper,lem:gulliksen}.
On the other hand, $\eqref{prop:criterion_lci} \implies \eqref{prop:criterion_all}$ is not so obvious.

If $R$ is the quotient of a regular ring by a regular sequence, then cohomology operators ensure that $\oplus_{n\in \mathbb{Z}} \operatorname{Ext}^n_R (M,N)$ is a finitely generated module over a polynomial ring \cite{Gulliksen:1974,Eisenbud:1980,Avramov/Grayson:2002}.
However, for a globalization, there are two obstacles:
First, the operators depend on a presentation of the local ring.
Second, local operators need not control computations of $\operatorname{Hom}(E,F[n])$ from the $\operatorname{\mathcal{E}\! \mathit{xt}}^q(E,F)$.

For the first obstacle, we use that the operators arise from Hochschild classes over $k$, which do not depend on a presentation.
Variants have appeared and seem to be well-known, see e.g.\ \cite[\S 7]{Snashall/Solberg:2004}, \cite[Theorem 4.1]{Alvite/Majadas:2024}, and \cite{Avramov/Buchweitz:2000}, but we give a self-contained treatment with the functoriality needed to glue.
Given a finite type $k$-algebra $R$, $\operatorname{Ext}^2_{R\otimes_k R}(R,R)$ acts centrally on $D(R)$ by \Cref{lem:central}, whereas for complete intersections finite generation already holds.
See \Cref{thm:finite_generation}; cf.\ \cite[Theorem 3.3]{Benson/Greenlees:2009}.
This is globalized to a coherent $\mathcal{O}_X$-module $\mathcal{V}$ satisfying 
\begin{displaymath}
	\mathbf{R}\Delta_\ast\mathcal{V} \cong\operatorname{\mathcal{E}\! \mathit{xt}}^2(\mathbf{R}\Delta_\ast\mathcal{O}_X,\mathbf{R}\Delta_\ast\mathcal{O}_X).
\end{displaymath}
Here $\Delta\colon X\to X\times_k X$ is the diagonal.
Consequently, $\oplus_{q\in\mathbb{Z}}\operatorname{\mathcal{E}\! \mathit{xt}}^q(E,F)$ is a graded module over $\operatorname{Sym}_{\mathcal{O}_X}(\mathcal{V})$.
See \Cref{lem:global_hoch}.
In particular, it is locally finitely generated when $X$ is a local complete intersection.
See \Cref{prop:coherent_over_sym}.

For the second obstacle, we do not seek global operators, which would require global sections of $\mathcal{V}$.
Moreover, we do not claim finite generation of $\oplus_{n\in\mathbb{Z}}\operatorname{Hom}(E,F[n])$.
Instead, the even and odd parts of the above module yield coherent sheaves on $\operatorname{Proj}_X(\operatorname{Sym}_{\mathcal{O}_X}(\mathcal{V}))$.
Its twists push forward to $\operatorname{\mathcal{E}\! \mathit{xt}}^q(E,F)$ for $q\gg0$.
This replaces operators by geometry, which lies in the same vein as \cite{Burke/Walker:2015}.

As this scheme is proper over $k$, the cohomology of such twists has polynomial growth.
See \Cref{lem:proper_field_estimates_cohomology}.
The local-to-global spectral sequence yields \eqref{prop:criterion_all}.
See \Cref{thm:global_growth}.
In fact, this only requires complete intersection singularities along $\operatorname{Supp}(E)$.

\begin{ack}
	The author was supported by the ERC Advanced Grant 101095900-TriCatApp. 
	Large language models were used to assist with proofreading, refining the exposition, checking arguments, and exploring proof strategies.
\end{ack}

\section{Preliminaries}
\label{sec:prelim}
We follow the conventions of \cite{stacks-project}.
Let $X$ be a quasi-compact quasi-separated scheme.

\subsection{Categories}
\label{sec:prelim_categories}
$\operatorname{Mod}(X)$ is the Grothendieck abelian category of sheaves of $\mathcal{O}_X$-modules on the small Zariski site $X_{\textrm{Zar}}$ of $X$.
$\operatorname{Qcoh}(X)$ is the full subcategory of $\operatorname{Mod}(X)$ consisting of quasi-coherent sheaves.
$D(X) := D(\operatorname{Mod}(X))$ is the derived category of $\operatorname{Mod}(X)$.
$D_{\operatorname{qc}}(X)$ is the full subcategory of $D(X)$ consisting of complexes with quasi-coherent cohomology sheaves.
$D^b_{\operatorname{qc}}(X)$ is the full subcategory of $D_{\operatorname{qc}}(X)$ consisting of complexes with bounded cohomology.
$\operatorname{Perf}(X)$ is the full subcategory of perfect complexes in $D_{\operatorname{qc}}(X)$.

If $X$ is Noetherian, $\operatorname{coh}(X)$ is the full subcategory of $\operatorname{Mod}(X)$ consisting of coherent sheaves and $D^b_{\operatorname{coh}}(X)$ denotes the full subcategory of $D(X)$ consisting of complexes with bounded coherent cohomology. 
In particular, its objects are precisely the bounded pseudocoherent complexes.
For a Noetherian ring $R$, we abuse notation to write $D^b_{\operatorname{coh}}(R)$ for the full subcategory of $D(R)$ whose objects have bounded and finitely generated cohomology.
If $X$ is proper over a field $k$, $\operatorname{Hom}(E,F[n])$ is a finite-dimensional $k$-vector space for any $E,F\in D^b_{\operatorname{coh}}(X)$ and $n\in\mathbb{Z}$ \cite[\href{https://stacks.math.columbia.edu/tag/0D0D}{Tag 0D0D}]{stacks-project}.

\subsection{Support}
\label{sec:prelim_support}
Let $X$ be a Noetherian scheme.
For $M \in \operatorname{Qcoh}(X)$, $\operatorname{Supp}(M)
\subseteq |X|$ is the support of $M$.
See \cite[Tags \href{https://stacks.math.columbia.edu/tag/05JV}{05JV}, \href{https://stacks.math.columbia.edu/tag/056J}{056J}, and \href{https://stacks.math.columbia.edu/tag/01AT}{01AT}]{stacks-project}.
More generally, if $E \in D_{\operatorname{qc}}(X)$,
\begin{displaymath}
	\operatorname{Supp}(E) := \bigcup_{j \in \mathbb{Z}} \operatorname{Supp}(\mathcal{H}^j(E)) \subseteq |X|.
\end{displaymath}
Given a closed subset $Z \subseteq |X|$, $E\in D_{\operatorname{qc}}(X)$ is \textbf{supported on $Z$} if $\operatorname{Supp}(E) \subseteq Z$.
If $E\in \operatorname{Qcoh}(X)$ is coherent, then $\operatorname{Supp}(E)\subseteq |X|$ is closed \cite[\href{https://stacks.math.columbia.edu/tag/01Y5}{Tag 01Y5}]{stacks-project}.

\subsection{Internal homs}
\label{sec:prelim_internal_homs}
Let $X$ be a Noetherian scheme.
Fix $E,G\in D(X)$.
The derived tensor product $E\otimes^{\mathbf{L}} G$ and the derived sheaf Hom $\operatorname{\mathbb{R}\mathcal{H}\! \mathit{om}}(E,G)$ are objects of $D(X)$.
Here $(-)\otimes^{\mathbf{L}} E$ is left adjoint to $\operatorname{\mathbb{R}\mathcal{H}\! \mathit{om}}(E,-)$ on $D(X)$.
By \cite[Tags \href{https://stacks.math.columbia.edu/tag/08DX}{08DX} and \href{https://stacks.math.columbia.edu/tag/0FPB}{0FPB}]{stacks-project}, $D_{\operatorname{qc}}(X)$ is a symmetric monoidal category with $\otimes^{\mathbf{L}}$.
In particular, $E\otimes^{\mathbf{L}} G \in D_{\operatorname{qc}}(X)$ for all $E,G\in D_{\operatorname{qc}}(X)$.
In general, $\operatorname{\mathbb{R}\mathcal{H}\! \mathit{om}}(E,G)$ need not have quasi-coherent cohomology even if $E$ and $G$ belong to $D_{\operatorname{qc}}(X)$.

We clarify what internal Hom is meant.
In this work, $\operatorname{\mathbb{R}\mathcal{H}\! \mathit{om}}$ always denotes the internal Hom of $D(X)$.
See \cite[\href{https://stacks.math.columbia.edu/tag/08DH}{Tag 08DH}]{stacks-project}.
It should not be confused with the internal Hom of the symmetric monoidal category $D_{\operatorname{qc}}(X)$.
That is, the right adjoint of $(-)\otimes^{\mathbf{L}} E$ on $D_{\operatorname{qc}}(X)$.
The latter can be obtained from $\operatorname{\mathbb{R}\mathcal{H}\! \mathit{om}}(E,-)$ by applying the right adjoint of the inclusion $D_{\operatorname{qc}}(X)\to D(X)$.
However, this is never used in our work.
The two coincide precisely if $\operatorname{\mathbb{R}\mathcal{H}\! \mathit{om}}(E,G)$ has quasi-coherent cohomology.
By \cite[\href{https://stacks.math.columbia.edu/tag/0D0C}{Tag 0D0C}]{stacks-project}, this is the case for $E,G\in D^b_{\operatorname{coh}}(X)$.
Given a ring $R$, write $\mathbf{R}\operatorname{Hom}_R$ for the derived Hom of $D(R)$.
Set $\operatorname{Ext}^q_R$ for its cohomology modules.

\subsection{Local complete intersections}
\label{sec:prelim_lci}
We follow \cite[\href{https://stacks.math.columbia.edu/tag/0AUH}{Tag 0AUH}]{stacks-project} for the definition of \textbf{regular sequences}.
Let $k$ be a field.
Suppose $R$ is a finite type $k$-algebra.
We say $R$ is a \textbf{global complete intersection over $k$} if there exists a $k$-algebra presentation $R\cong k[x_1,\ldots,x_n]/(f_1,\ldots,f_c)$ such that $\dim R = n-c$.
We say that $R$ is a \textbf{local complete intersection over $k$} if there exists an affine open covering of $\operatorname{Spec}(R)$ by global complete intersections over $k$.

Assume that $R$ is a local ring which is essentially of finite type over $k$.
We say that $R$ is a \textbf{complete intersection over $k$} if there exists an essentially of finite type local $k$-algebra $S$ which is regular, a regular sequence $f_1,\ldots,f_c\in S$, and a $k$-algebra isomorphism $R \cong S/(f_1,\ldots,f_c)$.
See \cite[Tags \href{https://stacks.math.columbia.edu/tag/00S9}{00S9} and \href{https://stacks.math.columbia.edu/tag/00SD}{00SD}]{stacks-project}.
A finitely presented $k$-scheme $X$ is a \textbf{local complete intersection over $k$} if each $\mathcal{O}_{X,x}$ is a complete intersection over $k$.

A Noetherian local ring $R$ is called a \textbf{complete intersection} if its completion at the maximal ideal is isomorphic to a quotient of a regular local ring by an ideal generated by a regular sequence.
See \cite[\href{https://stacks.math.columbia.edu/tag/09Q3}{Tag 09Q3}]{stacks-project}.
More generally, we say a Noetherian scheme $X$ is a \textbf{local complete intersection} if $\mathcal{O}_{X,x}$ is a complete intersection for all $x\in |X|$.

Let $R$ be a regular ring, $\mathfrak{p}\subseteq R$ a prime ideal, and $I\subseteq \mathfrak{p}$ be an ideal.
By \cite[\href{https://stacks.math.columbia.edu/tag/09Q1}{Tag 09Q1}]{stacks-project}, the Noetherian local ring $R_\mathfrak{p}/I_\mathfrak{p}$ is a complete intersection if, and only if, $I_\mathfrak{p} \subseteq R_\mathfrak{p}$ is generated by a regular sequence.
In the setting of local rings essentially of finite type over a field, the notions of \cite[Tags \href{https://stacks.math.columbia.edu/tag/00SD}{00SD} and \href{https://stacks.math.columbia.edu/tag/09Q3}{09Q3}]{stacks-project} coincide.
See \cite[\href{https://stacks.math.columbia.edu/tag/09Q6}{Tag 09Q6}]{stacks-project}.

Let $X$ be a finitely presented $k$-scheme.
Suppose $x\in |X|$ is such that $\mathcal{O}_{X,x}$ is a complete intersection over $k$.
After choosing an affine open neighborhood of $x$, and shrinking if necessary, \cite[\href{https://stacks.math.columbia.edu/tag/00SG}{Tag 00SG}]{stacks-project} allows us to find an affine open neighborhood $U=\operatorname{Spec}(R)$ of $x$ such that $R$ is a global complete intersection over $k$.
We can shrink $U$ further so that $R\cong B/(f_1,\ldots,f_c)$ where $B$ is a regular finite type $k$-algebra and $f_1,\ldots,f_c$ is a regular sequence in $B$.
Indeed, fix a presentation $R\cong k[x_1,\ldots,x_n]/(f_1,\ldots,f_c)$ with $\dim R=n-c$.
Note that $f_1,\ldots,f_c$ need not be a regular sequence in $k[x_1,\ldots,x_n]$.
If $\mathfrak{q}\subseteq k[x_1,\ldots,x_n]$ is the prime corresponding to $x$, then $f_1,\ldots,f_c$ is a regular sequence in $k[x_1,\ldots,x_n]_\mathfrak{q}$ \cite[\href{https://stacks.math.columbia.edu/tag/00SC}{Tag 00SC}]{stacks-project}.
By \cite[\href{https://stacks.math.columbia.edu/tag/061L}{Tag 061L}]{stacks-project}, there exists $g\not\in\mathfrak{q}$ such that $f_1,\ldots,f_c$ is a regular sequence in $B:=k[x_1,\ldots,x_n]_g$.
Hence, if needed, we replace $U$ by the principal open subset defined by the image of $g$ in $R$.

By \cite[\href{https://stacks.math.columbia.edu/tag/00SH}{Tag 00SH}]{stacks-project}, $X$ is a local complete intersection over $k$ if, and only if, $\mathcal{O}_{X,x}$ is a complete intersection over $k$ for all closed points $x\in |X|$.
In particular, $X$ is a local complete intersection if, and only if, it is a local complete intersection over $k$.
Indeed, by the prior discussion, these two notions of complete intersection agree for each local ring of $X$.
Moreover, if $\mathcal{O}_{X,x}$ is a complete intersection for every closed point $x\in |X|$, then each closed point has an affine open neighborhood which is a global complete intersection over $k$.
In particular, all local rings of such a neighborhood are complete intersections over $k$ \cite[\href{https://stacks.math.columbia.edu/tag/00SH}{Tag 00SH}]{stacks-project}.
Since every point of the quasi-compact scheme $X$ specializes to a closed point, such affine open neighborhoods cover $X$.

A sequence $\{a_n\}_{n\geq 0}$ of non-negative numbers has \textbf{polynomial growth} if there are constants $c,d\geq 0$ such that $a_n\leq c(n+1)^d$ for all $n\geq 0$.

\begin{lemma}
	[Gulliksen]
	\label{lem:gulliksen}
	A Noetherian local ring $R$ with residue field $\kappa$ is a complete intersection if, and only if, the Betti numbers of $\kappa$ over $R$ have polynomial growth.
\end{lemma}

\begin{proof}
	See \cite[Theorem 8.1.2]{Avramov:1998}.
	Loc.\ cit.\ pulls from \cite{Gulliksen:1971,Gulliksen:1974,Gulliksen:1980}.
\end{proof}

\subsection{Affine passages}
\label{sec:prelim_affine_passage}
Let $X$ be a Noetherian scheme.
Suppose $j\colon U=\operatorname{Spec}(R)\to X$ is an open immersion.
By \cite[\href{https://stacks.math.columbia.edu/tag/06Z0}{Tag 06Z0}]{stacks-project}, there exists an adjoint equivalence
\begin{displaymath}
	\widetilde{(-)}\colon D(R) \leftrightarrows D_{\operatorname{qc}}(U)\colon
	\mathbf{R}\Gamma(U,-).
\end{displaymath}
Given $E,F\in D^b_{\operatorname{coh}}(X)$, set $E_U:=\mathbf{R}\Gamma(U,\mathbf{L}j^\ast E)$ and $F_U:=\mathbf{R}\Gamma(U,\mathbf{L}j^\ast F)$, which belong to $D^b_{\operatorname{coh}}(R)$.
This yields canonical isomorphisms $\widetilde{E_U}\cong \mathbf{L}j^\ast E$ and $\widetilde{F_U}\cong \mathbf{L}j^\ast F$.
As sheafification is exact, $\mathcal{H}^q(\widetilde{M})\cong
\widetilde{H^q(M)}$ for every $M\in D(R)$.
Moreover, for every $R$-module $N$, $\mathbf{R}\Gamma(U,\widetilde{N})\cong N$.
Applying \cite[Tags \href{https://stacks.math.columbia.edu/tag/0B6A}{0B6A}, \href{https://stacks.math.columbia.edu/tag/08DL}{08DL}, and \href{https://stacks.math.columbia.edu/tag/0A6H}{0A6H}]{stacks-project}, it follows that
\begin{equation}
	\label{eq:affine_derived_hom}
	\mathbf{R}\Gamma(U, \operatorname{\mathbb{R}\mathcal{H}\! \mathit{om}} (\mathbf{L}j^\ast E,\mathbf{L}j^\ast F))
	\cong\mathbf{R}\operatorname{Hom}_R(E_U,F_U).
\end{equation}

\subsection{Spectral sequence for Hom sets}
\label{sec:prelim_spectral_sequence}
Let $X$ be a Noetherian scheme of finite Krull dimension $d$.
Fix $E,F\in D^b_{\operatorname{coh}}(X)$.
For $q\in \mathbb{Z}$, set $\operatorname{\mathcal{E}\! \mathit{xt}}^q(E,F)
:=\mathcal{H}^q(\operatorname{\mathbb{R}\mathcal{H}\! \mathit{om}}(E,F))$.
Choose $a,b\in \mathbb{Z}$ such that $\mathcal{H}^j(F)=0$ for $j<a$ and $\mathcal{H}^j(E)=0$ for $j>b$.
As $X$ is Noetherian, $E$ and $F$ are pseudocoherent.
By \cite[Tags \href{https://stacks.math.columbia.edu/tag/08DH}{08DH} and \href{https://stacks.math.columbia.edu/tag/013K}{013K}]{stacks-project}, $\operatorname{\mathbb{R}\mathcal{H}\! \mathit{om}}(E,F)$ vanishes in degrees less than $a-b$.
Hence, $\operatorname{\mathcal{E}\! \mathit{xt}}^q (E,F) =0$ for $q<a-b$.
Moreover, \cite[\href{https://stacks.math.columbia.edu/tag/0D0C}{Tag 0D0C}]{stacks-project} implies $\operatorname{\mathbb{R}\mathcal{H}\! \mathit{om}}(E,F)$ has coherent cohomology, and so $\operatorname{\mathbb{R}\mathcal{H}\! \mathit{om}}(E,F) \in D^+_{\operatorname{coh}}(X)$.
Applying \cite[Proposition 22.70]{Gortz/Wedhorn:2023}, if $t_p\colon \operatorname{Spec}(\mathcal{O}_{X,p}) \to X$ is the canonical morphism for some $p\in |X|$, then
\begin{displaymath}
	\mathbf{L}(t_p)^\ast \operatorname{\mathbb{R}\mathcal{H}\! \mathit{om}}(E,F)
	\cong \operatorname{\mathbb{R}\mathcal{H}\! \mathit{om}}(\mathbf{L}(t_p)^\ast E,\mathbf{L}(t_p)^\ast F).
\end{displaymath}
If $p\not\in\operatorname{Supp}(E) \cap \operatorname{Supp}(F)$, then $\mathbf{L}(t_p)^\ast E=0$ or $\mathbf{L}(t_p)^\ast F=0$, so the right-hand side vanishes.
Hence, the support of $\operatorname{\mathbb{R}\mathcal{H}\! \mathit{om}}(E,F)$ is contained in $\operatorname{Supp}(E) \cap \operatorname{Supp}(F)$.
On an affine open $U=\operatorname{Spec}(R)$, using the notation of \Cref{sec:prelim_affine_passage}, $E_U$ can be represented by a complex of finite free $R$-modules vanishing in degrees greater than $b$, whereas $F_U$ can be represented by a bounded below complex of injective $R$-modules vanishing in degrees less than $a$.
By \cite[\href{https://stacks.math.columbia.edu/tag/08DL}{Tag 08DL}]{stacks-project}, there exists an isomorphism
\begin{displaymath}
	\operatorname{\mathbb{R}\mathcal{H}\! \mathit{om}}(E,F)|_U
	\cong \operatorname{\mathbb{R}\mathcal{H}\! \mathit{om}}(E|_U,F|_U).
\end{displaymath}
Hence, $\operatorname{\mathbb{R}\mathcal{H}\! \mathit{om}}(E|_U,F|_U)$ vanishes in degrees less than $a-b$ and has coherent cohomology.

By \cite[\href{https://stacks.math.columbia.edu/tag/0B6A}{Tag 0B6A}]{stacks-project}, there exist natural isomorphisms
\begin{displaymath}
	H^n\!(\mathbf{R}\Gamma(X, \operatorname{\mathbb{R}\mathcal{H}\! \mathit{om}}(E,F)))
	\cong \operatorname{Hom}(E,F[n]).
\end{displaymath}
For each $q\in \mathbb{Z}$, there exists a standard truncation triangle
\begin{displaymath}
	\begin{aligned}
		\tau^{\leq q-1} ( \operatorname{\mathbb{R}\mathcal{H}\! \mathit{om}}(E,F))
		&\to \tau^{\leq q}( \operatorname{\mathbb{R}\mathcal{H}\! \mathit{om}}(E,F))
		\\&\to\operatorname{\mathcal{E}\! \mathit{xt}}^q(E,F)[-q]
		\to \tau^{\leq q-1} (\operatorname{\mathbb{R}\mathcal{H}\! \mathit{om}}(E,F))[1].
	\end{aligned}
\end{displaymath}
Applying $\mathbf{R}\Gamma(X,-)$ yields the local-to-global Ext spectral sequence
\begin{equation}
	\label{eq:local_to_global}
	E_2^{p,q}:=H^p(X,\operatorname{\mathcal{E}\! \mathit{xt}}^q(E,F))
	\Longrightarrow\operatorname{Hom}(E,F[p+q]).
\end{equation}
See \cite[Tags \href{https://stacks.math.columbia.edu/tag/0BKM}{0BKM} and \href{https://stacks.math.columbia.edu/tag/0BQP}{0BQP}]{stacks-project}.
Since $\operatorname{\mathbb{R}\mathcal{H}\! \mathit{om}}(E,F) \in D^+_{\operatorname{coh}}(X)$, it follows that the spectral sequence converges.
As $X$ has Krull dimension $d$, \cite[\href{https://stacks.math.columbia.edu/tag/0A3G}{Tag 0A3G}]{stacks-project} implies $H^p(X,B)=0$ for all $p>d$ and $\mathcal{O}_X$-module $B$.
Consequently, unless $0\leq p\leq d$ and $q\geq a-b$, it follows that $E_2^{p,q}=0$.
For every $n\in \mathbb{Z}$, $\operatorname{Hom}(E,F[n])$ has a finite filtration whose successive quotients are $E_\infty^{p,n-p}$ for $0\leq p\leq d$.

We discuss the $E_2$-terms.
Fix an open immersion $j\colon U=\operatorname{Spec}(R)\to X$.
By \eqref{eq:affine_derived_hom} and \cite[\href{https://stacks.math.columbia.edu/tag/01XB}{Tag 01XB}]{stacks-project},
\begin{displaymath}
	\begin{aligned}
		\Gamma(U,\operatorname{\mathcal{E}\! \mathit{xt}}^q (E,F))
		&\cong H^q\!(\mathbf{R}\Gamma(U,\operatorname{\mathbb{R}\mathcal{H}\! \mathit{om}} (E,F)|_U))
		\\&\cong H^q(\mathbf{R}\operatorname{Hom}_R(E_U,F_U))
		\\&=\operatorname{Ext}^q_R(E_U,F_U).
	\end{aligned}
\end{displaymath}
Consequently,
\begin{equation}
	\label{eq:affine_sheaf_ext}
	\operatorname{\mathcal{E}\! \mathit{xt}}^q (E,F)|_U
	\cong\widetilde{\operatorname{Ext}^q_R(E_U,F_U)}.
\end{equation}
See \Cref{sec:prelim_affine_passage}.
Pick $x\in U$ which corresponds to $\mathfrak{p}\subseteq R$.
By \eqref{eq:affine_sheaf_ext} and \cite[\href{https://stacks.math.columbia.edu/tag/0A6A}{Tag 0A6A}]{stacks-project},
\begin{equation}
	\label{eq:stalk_ext}
	\begin{aligned}
		(\operatorname{\mathcal{E}\! \mathit{xt}}^q(E,F))_x
		&\cong\operatorname{Ext}^q_R(E_U,F_U)\otimes_R R_{\mathfrak{p}}\\
		&\cong\operatorname{Ext}^q_{R_{\mathfrak{p}}}(E_U\otimes_R^{\mathbf{L}}R_{\mathfrak{p}},F_U\otimes_R^{\mathbf{L}}R_{\mathfrak{p}}).
	\end{aligned}
\end{equation}
Here the first isomorphism is the stalkwise localization relative to \eqref{eq:affine_sheaf_ext}.
Since $R\to R_{\mathfrak{p}}$ is flat, $E_U$ is pseudocoherent, and $F_U$ is bounded below, the second isomorphism holds.

\subsection{Integral transforms}
\label{sec:prelim_integral_transforms}
Let $S$ be a Noetherian scheme.
Suppose $Y_1$ and $Y_2$ are proper flat $S$-schemes.
Denote by $p_i\colon Y_1\times_S Y_2\to Y_i$ the canonical projections.
For $E\in D_{\operatorname{qc}}(Y_1\times_S Y_2)$, the \textbf{integral transform with kernel $E$} is the functor
\begin{displaymath}
	\Phi_E:=\mathbf{R}(p_2)_\ast(\mathbf{L}(p_1)^\ast(-)\otimes^{\mathbf{L}}E)\colon
	D_{\operatorname{qc}}(Y_1)\to D_{\operatorname{qc}}(Y_2).
\end{displaymath}
We say that $E\in D^b_{\operatorname{coh}}(Y_1\times_S Y_2)$ induces a \textbf{Fourier--Mukai partnership} (over $S$) if $\Phi_E$ restricts to an equivalence $D^b_{\operatorname{coh}}(Y_1)\to D^b_{\operatorname{coh}}(Y_2)$.
In this case, $Y_1$ and $Y_2$ are called \textbf{Fourier--Mukai $S$-partners}, and we say that this partnership is \textbf{given} by $E$.
If clear from context, we omit the `$S$-' and say `Fourier--Mukai partners'.
We say that $A\in D_{\operatorname{qc}}(Y_1\times_S Y_2)$ is \textbf{relatively perfect over $Y_i$} if $A\otimes^{\mathbf{L}} \mathbf{L}(p_i)^\ast D^b_{\operatorname{qc}}(Y_i)\subseteq D^b_{\operatorname{qc}}(Y_1\times_S Y_2)$.
By \cite[Corollary 1.4]{GuisadoVillaalgordo/Lank:2026}, a pseudocoherent complex $E$ on $Y_1\times_S Y_2$ is relatively perfect over $Y_1$ (resp.\ $Y_2$) if, and only if, $\Phi_E (D^b_{\operatorname{coh}}(Y_1))\subseteq D^b_{\operatorname{coh}}(Y_2)$ (resp.\ $\Phi_E (\operatorname{Perf}(Y_1))\subseteq \operatorname{Perf}(Y_2)$).
In both cases, any such $E$ must have bounded cohomology.
See \cite{GuisadoVillaalgordo/Lank:2026} for details.

\section{Auxiliary lemma}
\label{sec:local_lemmas}
We prove an auxiliary lemma.

\begin{lemma}
	\label{lem:skyscraper}
	Let $k$ be a field.
	Suppose $X$ is a finitely presented $k$-scheme.
	Choose a closed point $x\in |X|$ with corresponding closed immersion
	$i_x\colon \operatorname{Spec}(\kappa(x))\to X$.
	For every $n\in\mathbb{Z}$, there exists a natural isomorphism
	\begin{equation}
		\label{eq:skyscraper}
		\operatorname{Hom}(\mathbf{R}(i_x)_\ast\mathcal{O}_{\operatorname{Spec}(\kappa(x))},\mathbf{R}(i_x)_\ast\mathcal{O}_{\operatorname{Spec}(\kappa(x))}[n])
		\cong \operatorname{Ext}^n_{\mathcal{O}_{X,x}}(\kappa(x),\kappa(x))
	\end{equation}
	where the right-hand side is computed in $D(\mathcal{O}_{X,x})$.
	In particular, for every $n\geq 0$, the $k$-dimension of the left-hand side is $[\kappa(x):k]$ times the $n$-th Betti number of $\kappa(x)$ over $\mathcal{O}_{X,x}$.
\end{lemma}

\begin{proof}
	Let $\mathcal{I}\subseteq\mathcal{O}_X$ be the ideal sheaf corresponding to $i_x$.
	Since $i_x$ is affine, there exists a natural isomorphism $(i_x)_\ast\to\mathbf{R}(i_x)_\ast$ on quasi-coherent sheaves \cite[\href{https://stacks.math.columbia.edu/tag/0G9R}{Tag 0G9R}]{stacks-project}.
	Hence, $\mathbf{R}(i_x)_\ast\mathcal{O}_{\operatorname{Spec}(\kappa(x))}$ is concentrated in degree zero and supported on $\{x\}$.

	Choose an open immersion $j\colon U:=\operatorname{Spec}(R)\to X$ with $x\in U$.
	Suppose $\mathfrak{m}\subseteq R$ corresponds to $x$.
	Recall that
	\begin{displaymath}
		\mathbf{R}\Gamma(U,\mathbf{L}j^\ast\mathbf{R}(i_x)_\ast\mathcal{O}_{\operatorname{Spec}(\kappa(x))})
		\cong R/\mathfrak{m}
	\end{displaymath}
	in $D(R)$, and $\widetilde{R/\mathfrak{m}} \cong\mathbf{L}j^\ast\mathbf{R}(i_x)_\ast\mathcal{O}_{\operatorname{Spec}(\kappa(x))}$.
	See \Cref{sec:prelim_affine_passage}.
	Since $R$ is Noetherian, $R/\mathfrak{m}$ is pseudocoherent.
	By \cite[\href{https://stacks.math.columbia.edu/tag/064U}{Tag 064U}]{stacks-project}, $R/\mathfrak{m}$ can be represented by a bounded above complex $P^\bullet$ of finite free $R$-modules.
	By \cite[\href{https://stacks.math.columbia.edu/tag/0A66}{Tag 0A66}]{stacks-project}, $\operatorname{Hom}^\bullet(P^\bullet,R/\mathfrak{m})$ computes $\mathbf{R}\operatorname{Hom}_R(R/\mathfrak{m},R/\mathfrak{m})$ in $D(R)$.
	As each term of this complex is a finite direct sum of copies of $R/\mathfrak{m}$, its cohomology modules are finite-dimensional vector spaces over $R/\mathfrak{m}$ and annihilated by $\mathfrak{m}$.
	By \eqref{eq:affine_sheaf_ext}, for every $q\geq 0$,
	\begin{displaymath}
		\operatorname{\mathcal{E}\! \mathit{xt}}^q(\mathbf{R}(i_x)_\ast\mathcal{O}_{\operatorname{Spec}(\kappa(x))},\mathbf{R}(i_x)_\ast\mathcal{O}_{\operatorname{Spec}(\kappa(x))})|_U
		\cong
		\widetilde{\operatorname{Ext}^q_R(R/\mathfrak{m},R/\mathfrak{m})}.
	\end{displaymath}
	The $\mathcal{O}_U$-module on the right is coherent, annihilated by $\mathcal{I}|_U=\widetilde{\mathfrak{m}}$, and supported on $\{x\}$.
	By \eqref{eq:stalk_ext}, and using that $(R/\mathfrak{m})\otimes_R R_{\mathfrak{m}}\cong\kappa(x)$, there exists an isomorphism of $\mathcal{O}_{X,x}$-modules
	\begin{equation}
		\label{eq:skyscraper_ext}
		(\operatorname{\mathcal{E}\! \mathit{xt}}^q(\mathbf{R}(i_x)_\ast\mathcal{O}_{\operatorname{Spec}(\kappa(x))},\mathbf{R}(i_x)_\ast\mathcal{O}_{\operatorname{Spec}(\kappa(x))}))_x
		\cong\operatorname{Ext}^q_{\mathcal{O}_{X,x}}(\kappa(x),\kappa(x)).
	\end{equation}
	Here the Ext group on the right is computed over $\mathcal{O}_{X,x}$, whereas the isomorphism is induced by localization from $R$ to $R_{\mathfrak{m}}=\mathcal{O}_{X,x}$.

	Moreover, on every open subset not containing $x$, the restriction of $\mathbf{R}(i_x)_\ast\mathcal{O}_{\operatorname{Spec}(\kappa(x))}$ is zero.
	Consequently, for every $q\geq 0$, the coherent sheaf
	\begin{displaymath}
		\operatorname{\mathcal{E}\! \mathit{xt}}^q(\mathbf{R}(i_x)_\ast\mathcal{O}_{\operatorname{Spec}(\kappa(x))},\mathbf{R}(i_x)_\ast\mathcal{O}_{\operatorname{Spec}(\kappa(x))})
	\end{displaymath}
	is supported on $\{x\}$ and annihilated by $\mathcal{I}$.
	By \cite[\href{https://stacks.math.columbia.edu/tag/01QY}{Tag 01QY}]{stacks-project}, it follows that
	\begin{displaymath}
		\begin{aligned}
			&\operatorname{\mathcal{E}\! \mathit{xt}}^q(\mathbf{R}(i_x)_\ast\mathcal{O}_{\operatorname{Spec}(\kappa(x))},\mathbf{R}(i_x)_\ast\mathcal{O}_{\operatorname{Spec}(\kappa(x))})\\
			&\qquad\cong(i_x)_\ast (i_x)^\ast\operatorname{\mathcal{E}\! \mathit{xt}}^q(\mathbf{R}(i_x)_\ast\mathcal{O}_{\operatorname{Spec}(\kappa(x))},\mathbf{R}(i_x)_\ast\mathcal{O}_{\operatorname{Spec}(\kappa(x))}).
		\end{aligned}
	\end{displaymath}
	The pullback of this sheaf to $\operatorname{Spec}(\kappa(x))$ corresponds to the tensor product of its stalk at $x$ with $\kappa(x)$ over $\mathcal{O}_{X,x}$.
	Since the stalk is annihilated by the maximal ideal of $\mathcal{O}_{X,x}$, the canonical morphism from the stalk to this tensor product is an isomorphism.
	Using \eqref{eq:skyscraper_ext},
	\begin{displaymath}
		\begin{aligned}
			&\operatorname{\mathcal{E}\! \mathit{xt}}^q(\mathbf{R}(i_x)_\ast\mathcal{O}_{\operatorname{Spec}(\kappa(x))},\mathbf{R}(i_x)_\ast\mathcal{O}_{\operatorname{Spec}(\kappa(x))})\\
			&\qquad\cong(i_x)_\ast\widetilde{\operatorname{Ext}^q_{\mathcal{O}_{X,x}}(\kappa(x),\kappa(x))},
		\end{aligned}
	\end{displaymath}
	where the tilde denotes the quasi-coherent sheaf associated to the $\kappa(x)$-vector space $\operatorname{Ext}^q_{\mathcal{O}_{X,x}}(\kappa(x),\kappa(x))$ on $\operatorname{Spec}(\kappa(x))$.
	Since $i_x$ is affine, its higher direct images on quasi-coherent sheaves vanish.
	By the Leray spectral sequence and the vanishing of higher cohomology for quasi-coherent sheaves on $\operatorname{Spec}(\kappa(x))$, it follows that
	\begin{displaymath}
		\begin{aligned}
			H^0(X,\operatorname{\mathcal{E}\! \mathit{xt}}^q(\mathbf{R}(i_x)_\ast\mathcal{O}_{\operatorname{Spec}(\kappa(x))},\mathbf{R}(i_x)_\ast\mathcal{O}_{\operatorname{Spec}(\kappa(x))}))
			&\cong\operatorname{Ext}^q_{\mathcal{O}_{X,x}}(\kappa(x),\kappa(x)),\\
			H^p(X,\operatorname{\mathcal{E}\! \mathit{xt}}^q(\mathbf{R}(i_x)_\ast\mathcal{O}_{\operatorname{Spec}(\kappa(x))},\mathbf{R}(i_x)_\ast\mathcal{O}_{\operatorname{Spec}(\kappa(x))}))
			&=0\qquad(p>0).
		\end{aligned}
	\end{displaymath}

	Furthermore, for $q<0$, we have
	\begin{displaymath}
		\operatorname{\mathcal{E}\! \mathit{xt}}^q(\mathbf{R}(i_x)_\ast\mathcal{O}_{\operatorname{Spec}(\kappa(x))},\mathbf{R}(i_x)_\ast\mathcal{O}_{\operatorname{Spec}(\kappa(x))})=0.
	\end{displaymath}
	Indeed, $\mathbf{R}(i_x)_\ast\mathcal{O}_{\operatorname{Spec}(\kappa(x))}$ is concentrated in degree zero.
	Hence, the local-to-global spectral sequence \eqref{eq:local_to_global} has only its $p=0$ column nonzero.
	Note that every differential on the second or a later page has its source or its target outside this column.
	This implies the spectral sequence degenerates at $E_2$.
	Consequently, the edge morphism gives a natural isomorphism from the left-hand side of \eqref{eq:skyscraper} to $E_2^{0,n}$, which is $\operatorname{Ext}^n_{\mathcal{O}_{X,x}}(\kappa(x),\kappa(x))$ for $n\geq 0$ and zero for $n<0$.
	This yields the first claim.

	We prove the last claim.
	Choose a minimal free resolution of $\kappa(x)$ over the Noetherian local ring $\mathcal{O}_{X,x}$.
	Its term in homological degree $n$ is free of rank $\beta_n^{\mathcal{O}_{X,x}}(\kappa(x))$.
	Moreover, the image of each differential is contained in the maximal ideal times its target.
	Applying the ordinary module Hom into $\kappa(x)$ gives a complex with zero differentials.
	Hence, for every $n\geq 0$, $\operatorname{Ext}^n_{\mathcal{O}_{X,x}}(\kappa(x),\kappa(x))$ is isomorphic to $\kappa(x)^{\oplus \beta_n^{\mathcal{O}_{X,x}}(\kappa(x))}$.
	Since $x$ is a closed point of a finite type $k$-scheme, $\kappa(x)$ is a finite extension of $k$.
	Thus, restriction of scalars to $k$ proves the last claim.
\end{proof}

\section{Local generation}
\label{sec:local}
Let $k$ be a field.
We fix notation.

\begin{notation}
	\label{not:local_action}
	Let $R$ be a finite type $k$-algebra.
	The diagonal $R$-bimodule $R$ is an object of $D(R\otimes_k R)$.
	Given $\xi\in\operatorname{Ext}^2_{R\otimes_k R}(R,R)$, there exists $\xi\colon R\to R[2]$ in $D(R\otimes_k R)$.
	For every $M\in D(R)$, tensoring over the right $R$-action $(-)\otimes^{\mathbf{L}}_R M$ gives $\xi\otimes_R^{\mathbf{L}}M\colon M\to M[2]$ in $D(R)$.
	Here the left $R$-action is fixed, and we use the natural identification $R\otimes_R^{\mathbf{L}}M\cong M$.
	In geometric notation, let $X=\operatorname{Spec}(R)$, $\Delta\colon X\to X\times_k X$ be the diagonal, and $\pi_i\colon X\times_k X\to X$ be the canonical projections.
	Under the affine equivalence, $\xi$ corresponds to some $\mathbf{R}\Delta_\ast\mathcal{O}_X \to \mathbf{R}\Delta_\ast\mathcal{O}_X[2]$.
	Tensoring with $\mathbf{L}(\pi_2)^\ast\widetilde{M}$, and applying $\mathbf{R}(\pi_1)_\ast$, yields $\widetilde{M}\to\widetilde{M}[2]$. This morphism corresponds to $\xi\otimes_R^{\mathbf{L}}M$.
\end{notation}

\begin{lemma}
	\label{lem:central}
	Let $\xi\in\operatorname{Ext}^2_{R\otimes_k R}(R,R)$.
	Choose $M,N\in D(R)$.
	For every $u\colon M\to N[n]$,
	\begin{displaymath}
		(\xi\otimes_R^{\mathbf{L}}N)[n]\circ u
		=u[2]\circ(\xi\otimes_R^{\mathbf{L}}M).
	\end{displaymath}
	Consequently, $\oplus_{n\in\mathbb{Z}}\operatorname{Ext}^n_R(M,N)$ is a graded module over the symmetric algebra
	\begin{displaymath}
		\operatorname{Sym}_R(\operatorname{Ext}^2_{R\otimes_k R}(R,R))
	\end{displaymath}
	where the Ext module inside the symmetric algebra is placed in degree two.
\end{lemma}

\begin{proof}
	Recall that the derived tensor product over the right $R$-action is a functor of two variables
	\begin{displaymath}
		(-)\otimes_R^{\mathbf{L}}(-)\colon D(R\otimes_k R)\times D(R)\to D(R).
	\end{displaymath}
	It is exact in each variable.
	Geometrically, under the affine equivalences, this functor sends a kernel and a complex to the image of the complex under the integral transform with that kernel (as in \Cref{not:local_action}).
	Fix $u\colon M\to N[n]$.
	Applying $(-)\otimes_R^{\mathbf{L}}(-)$ to the pair $\xi\colon R\to R[2]$ and $u$ yields a commutative square in $D(R)$:
	\begin{displaymath}
		\begin{tikzcd}[column sep=huge]
			R\otimes_R^{\mathbf{L}}M \arrow[r,"\xi\otimes_R^{\mathbf{L}}M"] \arrow[d,"R\otimes_R^{\mathbf{L}}u"'] & {R[2]\otimes_R^{\mathbf{L}}M} \arrow[d,"{R[2]\otimes_R^{\mathbf{L}}u}"] \\
			{R\otimes_R^{\mathbf{L}}N[n]} \arrow[r,"{\xi\otimes_R^{\mathbf{L}}N[n]}"'] & {R[2]\otimes_R^{\mathbf{L}}N[n].}
		\end{tikzcd}
	\end{displaymath}
	Note that the identification $R\otimes_R^{\mathbf{L}}M\cong M$ is natural in $M$.
	Applying this identification, the left vertical arrow corresponds to $u$ and the right vertical arrow corresponds to $u[2]$.
	Indeed, the isomorphism $R[2]\otimes_R^{\mathbf{L}}(-)\cong (R\otimes_R^{\mathbf{L}}(-))[2]\cong [2]$ is natural in the second variable.
	Hence,
	\begin{displaymath}
		(\xi\otimes_R^{\mathbf{L}}N[n])\circ u
		=u[2]\circ(\xi\otimes_R^{\mathbf{L}}M).
	\end{displaymath}
	Moreover, $\xi\otimes_R^{\mathbf{L}}N[n]$ identifies with $(\xi\otimes_R^{\mathbf{L}}N)[n]$.
	Indeed, the isomorphism between the derived tensor product with $N[n]$ and the $n$-fold shift of the derived tensor product with $N$ is natural in the first variable.
	Furthermore, moving it past the even shift $[2]$ gives the sign $(-1)^{2n}=1$.
	This proves the first claim.

	For $\xi\in\operatorname{Ext}^2_{R\otimes_k R}(R,R)$ and $u\in\operatorname{Ext}^n_R(M,N)$, set
	\begin{displaymath}
		\xi\cdot u:=u[2]\circ(\xi\otimes_R^{\mathbf{L}}M)
		\in\operatorname{Ext}^{n+2}_R(M,N).
	\end{displaymath}
	By the first claim, $\xi\cdot u =(\xi\otimes_R^{\mathbf{L}}N)[n]\circ u$.
	We check that these operators commute.
	Choose $\zeta\in\operatorname{Ext}^2_{R\otimes_k R}(R,R)$.
	Applying the first claim with $N=M$, $n=2$, and $u=\zeta\otimes_R^{\mathbf{L}}M$ gives
	\begin{displaymath}
		(\xi\otimes_R^{\mathbf{L}}M)[2]\circ
		(\zeta\otimes_R^{\mathbf{L}}M)
		=
		(\zeta\otimes_R^{\mathbf{L}}M)[2]\circ
		(\xi\otimes_R^{\mathbf{L}}M).
	\end{displaymath}
	Hence, for every $u\in\operatorname{Ext}^n_R(M,N)$,
	\begin{displaymath}
		\begin{aligned}
			\xi\cdot(\zeta\cdot u)
			&=u[4]\circ(\zeta\otimes_R^{\mathbf{L}}M)[2]\circ(\xi\otimes_R^{\mathbf{L}}M)\\
			&=u[4]\circ(\xi\otimes_R^{\mathbf{L}}M)[2]\circ(\zeta\otimes_R^{\mathbf{L}}M)\\
			&=\zeta\cdot(\xi\cdot u).
		\end{aligned}
	\end{displaymath}
	Consequently, the actions of $\xi$ and $\zeta$ on $\oplus_{n\in\mathbb{Z}}\operatorname{Ext}^n_R(M,N)$ commute.

	We check compatibility with the $R$-module structures.
	The kernel of the multiplication morphism $R\otimes_k R\to R$ annihilates $\operatorname{Ext}^2_{R\otimes_k R}(R,R)$.
	Indeed, an element of this kernel acts on $\xi\colon R\to R[2]$ by composition with its multiplication on the target, and it acts as zero on the diagonal bimodule $R$.
	Hence, the two $R$-actions on the Ext module agree, which we regard as an $R$-module.
	Pick $r\in R$.
	Note that $r\xi$ is the composition of $\xi$ with multiplication by $r\otimes 1$ on the source $R$.
	Tensoring over the right $R$-action fixes the left $R$-action.
	Hence, under the natural isomorphism $R\otimes_R^{\mathbf{L}}M\cong M$, this multiplication corresponds to multiplication by $r$ on $M$.
	As composition in $D(R)$ is $R$-bilinear,
	\begin{displaymath}
		(r\xi)\cdot u
		=u[2]\circ(\xi\otimes_R^{\mathbf{L}}M)\circ(r\cdot\operatorname{id}_M)
		=r(\xi\cdot u).
	\end{displaymath}
	Note the rule $\xi\mapsto\xi\otimes_R^{\mathbf{L}}M$ is additive, and each operator $u\mapsto\xi\cdot u$ is $R$-linear.
	Consequently, sending $\xi$ to the operator $u\mapsto\xi\cdot u$ is an $R$-linear morphism from $\operatorname{Ext}^2_{R\otimes_k R}(R,R)$ to the $R$-linear endomorphisms of degree two of $\oplus_{n\in\mathbb{Z}}\operatorname{Ext}^n_R(M,N)$.
	In particular, its values commute with one another.
	By the universal property of the symmetric algebra, it extends uniquely to the claimed graded action of $\operatorname{Sym}_R(\operatorname{Ext}^2_{R\otimes_k R}(R,R))$.
	This completes the proof.
\end{proof}

\begin{remark}
	\label{rmk:bar_notation}
	Let $A\to R$ be a surjection of finite type $k$-algebras.
	Denote the kernel of $A\to R$ by $I$.
	Define $\mathcal{T}_{R/A}:=(R\otimes_k R)\otimes_{A\otimes_k A}^{\mathbf{L}}A$ in $D(R\otimes_k R)$ where $A$ is the diagonal $A$-bimodule.
	We describe this object using the two-sided bar resolution of $A$ (see e.g.\ \cite[\S 8.6.12]{Weibel:1994}).
	Since $k$ is a field, the bar resolution has terms $A^{\otimes_k(n+2)}$ in homological degree $n\geq0$, which are free $A\otimes_k A$-modules.
	By tensoring this resolution over $A\otimes_k A$ with $R\otimes_k R$, we obtain a complex whose term in homological degree $n$ is $R\otimes_k A^{\otimes_k n}\otimes_k R$.
	This complex computes $\mathcal{T}_{R/A}$ in $D(R\otimes_k R)$, with the two $R$-actions on the outer factors.
	To identify it with $R\otimes_A^{\mathbf{L}}R$, tensor the bar resolution of $A$ over its right $A$-action with $R$.
	The resulting complex is a resolution of $R$ by free left $A$-modules with a compatible right $R$-action: its terms are $A\otimes_k A^{\otimes_k n}\otimes_k R$, and the usual contracting homotopy of the augmented bar complex is right $R$-linear.
	Tensoring this resolution over the left $A$-action with $R$ gives the above complex of $R\otimes_k R$-modules.
	In particular, $R\otimes_A^{\mathbf{L}}R$ is realized in $D(R\otimes_k R)$ by this complex, and for every $n\geq 0$ there is an isomorphism $H^{-n}(\mathcal{T}_{R/A})\cong\operatorname{Tor}^A_n(R,R)$ of $R\otimes_k R$-modules.
	Here the two actions on Tor are induced by the two arguments.
	In degree zero, multiplication induces an isomorphism $H^0(\mathcal{T}_{R/A}) \cong R\otimes_A R \cong R$ of $R\otimes_k R$-modules where $R$ has its diagonal bimodule structure.
	In degree minus one, tensoring the exact sequence
	\begin{displaymath}
		0\to I\to A\to R\to 0
	\end{displaymath}
	with $R$ over $A$ yields
	\begin{displaymath}
		0\to\operatorname{Tor}^A_1(R,R)
		\to I\otimes_A R
		\to R
		\to R\otimes_A R
		\to0.
	\end{displaymath}
	The morphism $I\otimes_A R\to R$ is zero.
	Indeed, its image is the image of $I$ in $R$, and so this yields
	\begin{displaymath}
		H^{-1}(\mathcal{T}_{R/A})
		\cong\operatorname{Tor}^A_1(R,R)
		\cong I\otimes_A R
		\cong I/I^2.
	\end{displaymath}
	The identifications in degree minus one are initially of $A$-modules, and are natural for morphisms of surjections. We check that they are identifications of $R\otimes_k R$-modules, with the diagonal action on $I/I^2$.
	Indeed, under the bar complex description, the class of $i\in I$ is represented by the cycle $1\otimes i\otimes1$.
	For $a\in A$, the bar differentials identify the classes of $\overline{a}\otimes i\otimes1$, $1\otimes ai\otimes1$, and $1\otimes i\otimes\overline{a}$ where $\overline{a}$ denotes the image of $a$ in $R$.
	Hence, the two $R$-actions on $H^{-1}(\mathcal{T}_{R/A})$ agree, and in fact coincide with the natural $R$-module structure on $I/I^2$.
	Since $\mathcal{T}_{R/A}$ has no positive cohomology, the standard truncation triangle gives a connecting morphism $\theta_{R/A}$ in $D(R\otimes_k R)$:
	\begin{equation}
		\label{eq:truncation_triangle}
		(I/I^2)[1]\to\tau^{\geq -1}\mathcal{T}_{R/A}\to R
		\xrightarrow{\theta_{R/A}}(I/I^2)[2].
	\end{equation}
	As both $I/I^2$ and $R$ have diagonal $R$-bimodule structures, every $R$-linear morphism $\nu\colon I/I^2\to R$ is a morphism of $R\otimes_k R$-modules.
	Consequently, $\nu[2]\circ\theta_{R/A}$ yields an element of $\operatorname{Ext}^2_{R\otimes_k R}(R,R)$.
\end{remark}

\begin{lemma}
	\label{lem:theta_functorial}
	Let $A\to A^\prime\to R$ be surjections of finite type $k$-algebras.
	\begin{enumerate}
		\item \label{lem:theta_functorial_base}
		Let $I$ and $J$ respectively be the kernels of $A\to R$ and $A^\prime\to R$.
		Set $\pi\colon I/I^2\to J/J^2$ to be the natural morphism.
		Then $\theta_{R/A^\prime}=\pi[2]\circ\theta_{R/A}$ in $D(R\otimes_k R)$.
		\item \label{lem:theta_functorial_target}
		Let $I^\prime$ and $I$ respectively be the kernels of $A\to A^\prime$ and $A\to R$.
		Write $q\colon A^\prime\to R$ for the quotient morphism and $\iota\colon I^\prime/(I^\prime)^2\to I/I^2$ for the natural morphism.
		Then $\theta_{R/A}\circ q=\iota[2]\circ\theta_{A^\prime/A}$ in $D(A^\prime\otimes_k A^\prime)$ (here $\mathcal{T}_{R/A}$ is regarded as an $A^\prime$-bimodule by restriction of scalars).
	\end{enumerate}
\end{lemma}

\begin{proof}
	We use the bar complexes of \Cref{rmk:bar_notation}.
	Towards the first claim, the surjection $A\to A^\prime$ induces a morphism for every $n\geq 0$,
	\begin{displaymath}
		R\otimes_k A^{\otimes_k n}\otimes_k R
		\to R\otimes_k (A^\prime)^{\otimes_k n}\otimes_k R
	\end{displaymath}
	which is the identity on the two outer factors.
	These morphisms are $R\otimes_k R$-linear and commute with the bar differentials.
	Hence, they define a morphism $\mathcal{T}_{R/A}\to\mathcal{T}_{R/A^\prime}$ in $D(R\otimes_k R)$.
	In homological degree zero, it is the identity of $R\otimes_k R$, and hence it induces the identity on $H^0\cong R$.
	In homological degree one, it assigns the cycle $1\otimes i\otimes 1$ (for $i\in I$) to the cycle $1\otimes i^\prime\otimes 1$ where $i^\prime\in J$ is the image of $i$.
	By the description of $H^{-1}$ in \Cref{rmk:bar_notation}, it induces $\pi$ on $H^{-1}$.
	Recall that the distinguished triangle \eqref{eq:truncation_triangle} is obtained from the canonical truncation triangle of the standard $t$-structure.
	In this situation, these canonical truncation triangles are functorial \cite[Tags \href{https://stacks.math.columbia.edu/tag/08J5}{08J5} and \href{https://stacks.math.columbia.edu/tag/0152}{0152}]{stacks-project}.
	Hence, the induced morphism of truncation triangles gives the asserted compatibility of the connecting morphisms.
	Indeed, we obtain a morphism of distinguished triangles, and in particular a commutative square in $D(R\otimes_k R)$:
	\begin{displaymath}
		\begin{tikzcd}[column sep=large]
			R \arrow[r,"\theta_{R/A}"] \arrow[d,"\operatorname{id}"'] & {(I/I^2)[2]} \arrow[d,"{\pi[2]}"] \\
			R \arrow[r,"\theta_{R/A^\prime}"'] & {(J/J^2)[2].}
		\end{tikzcd}
	\end{displaymath}
	This is the first equality.

	We prove the second claim.
	The quotient morphism $q\colon A^\prime\to R$ induces a morphism for every $n\geq 0$,
	\begin{displaymath}
		A^\prime\otimes_k A^{\otimes_k n}\otimes_k A^\prime
		\to R\otimes_k A^{\otimes_k n}\otimes_k R
	\end{displaymath}
	which is $q$ on the two outer factors and the identity on the inner ones.
	These morphisms are $A^\prime\otimes_k A^\prime$-linear, and they commute with the bar differentials.
	Hence, they define some $\mathcal{T}_{A^\prime/A}\to\mathcal{T}_{R/A}$ in $D(A^\prime\otimes_k A^\prime)$.
	In particular, it induces $q$ on $H^0$.
	In homological degree one, it assigns $1\otimes i\otimes 1$ (for $i\in I^\prime$) to the cycle $1\otimes i\otimes 1$ where $i$ is regarded as an element of $I$.
	Hence, it induces $\iota$ on $H^{-1}$.
	Since restriction of scalars is $t$-exact, it commutes with the standard truncation functors. 
	As before, the corresponding morphism of truncation triangles yields a commutative square in $D(A^\prime\otimes_k A^\prime)$:
	\begin{displaymath}
		\begin{tikzcd}[column sep=large]
			A^\prime \arrow[r,"\theta_{A^\prime/A}"] \arrow[d,"q"'] & {(I^\prime/(I^\prime)^2)[2]} \arrow[d,"{\iota[2]}"] \\
			R \arrow[r,"\theta_{R/A}"'] & {(I/I^2)[2].}
		\end{tikzcd}
	\end{displaymath}
	This is the second equality, which completes the proof.
\end{proof}

\begin{lemma}
	\label{lem:hypersurface}
	Let $A\to R$ be a surjection of finite type $k$-algebras with kernel $I=(f)$ where $f$ is a nonzerodivisor in $A$.
	Denote by $\nu\colon I/I^2\to R$ the morphism determined by sending the class of $f$ to $1$.
	Set $\chi:=\nu[2]\circ\theta_{R/A}$.
	For all $M,N\in D(R)$ and $n\in\mathbb{Z}$, the following sequence is exact:
	\begin{displaymath}
		\operatorname{Ext}^{n-2}_R(M,N)
		\xrightarrow{\chi}
		\operatorname{Ext}^{n}_R(M,N)
		\xrightarrow{\rho}
		\operatorname{Ext}^{n}_A(M,N)
	\end{displaymath}
	where $\chi$ sends $u\in\operatorname{Ext}_R^{n-2}(M,N)$ to $u[2]\circ(\chi\otimes_R^{\mathbf{L}}M)$ and $\rho$ is restriction of scalars.
\end{lemma}

\begin{proof}
	As $f$ is a nonzerodivisor, multiplication by $f$ on $A$ gives a free resolution of $R$ over $A$ of length one.
	Hence, $\operatorname{Tor}^A_i(R,R)=0$ for $i\geq 2$, and so, $\tau^{\geq -1}\mathcal{T}_{R/A}\cong\mathcal{T}_{R/A}$.
	Moreover, multiplication by $f$ is an isomorphism $A\to I$, and so $I/I^2\cong I\otimes_A R$ is a free $R$-module of rank one generated by the class of $f$.
	In particular, $\nu$ is an isomorphism.
	By replacing $I/I^2$ with $R$ via $\nu$, \eqref{eq:truncation_triangle} yields a distinguished triangle in $D(R\otimes_k R)$:
	\begin{displaymath}
		R[1]\to\mathcal{T}_{R/A}\to R
		\xrightarrow{\chi}R[2].
	\end{displaymath}
	Note that the middle morphism is the canonical truncation morphism under the identification of $H^0(\mathcal{T}_{R/A})$ with $R$.
	Under the identification of $\mathcal{T}_{R/A}$ with $R\otimes_A^{\mathbf{L}}R$ from \Cref{rmk:bar_notation}, it is induced by the multiplication morphism $R\otimes_A R\to R$.

	Now, tensor this distinguished triangle over the right $R$-action with $M$.
	By associativity of derived tensor products,
	\begin{displaymath}
		\mathcal{T}_{R/A}\otimes_R^{\mathbf{L}}M
		\cong(R\otimes_A^{\mathbf{L}}R)\otimes_R^{\mathbf{L}}M
		\cong R\otimes_A^{\mathbf{L}}M
	\end{displaymath}
	in $D(R)$.
	Under this identification, the middle morphism is the counit $\epsilon\colon R\otimes_A^{\mathbf{L}}M\to M$ of the adjunction between derived extension of scalars $D(A)\to D(R)$ and restriction of scalars $D(R)\to D(A)$.
	This gives a distinguished triangle in $D(R)$,
	\begin{displaymath}
		M[1]\to R\otimes_A^{\mathbf{L}}M
		\xrightarrow{\epsilon}M
		\xrightarrow{\chi\otimes_R^{\mathbf{L}}M}M[2].
	\end{displaymath}
	Applying $\operatorname{Hom}(-,N[n])$ in $D(R)$ yields an exact sequence
	\begin{displaymath}
		\operatorname{Hom}(M[2],N[n])
		\to\operatorname{Hom}(M,N[n])
		\to\operatorname{Hom}(R\otimes_A^{\mathbf{L}}M,N[n]).
	\end{displaymath}
	The first group is $\operatorname{Ext}^{n-2}_R(M,N)$, whereas the second is $\operatorname{Ext}^{n}_R(M,N)$.
	Moreover, the first morphism is precomposition with $\chi\otimes_R^{\mathbf{L}}M$.
	By adjunction, the third group identifies with $\operatorname{Ext}^n_A(M,N)$, where a morphism out of $R\otimes_A^{\mathbf{L}}M$ corresponds to its composition with the unit $M\to R\otimes_A^{\mathbf{L}}M$ in $D(A)$.
	Pick any $u\colon M\to N[n]$ in $D(R)$.
	The composition of the unit with $\epsilon$ is the identity of $M$ in $D(A)$ by the triangle identity.
	Hence, $u\circ\epsilon$ corresponds to the restriction of scalars of $u$.
	Consequently, the second morphism is $\rho$, and the asserted sequence is exact.
\end{proof}

\begin{lemma}
	\label{lem:restriction}
	Let $A\to A^\prime\to R$ be surjections of finite type $k$-algebras.
	Denote by $I^\prime$ and $I$ respectively the kernels of $A\to A^\prime$ and $A\to R$.
	Write $q\colon A^\prime\to R$ and $\iota\colon I^\prime/(I^\prime)^2\to I/I^2$ for the natural morphisms.
	Set $\nu^\prime\colon I^\prime/(I^\prime)^2\to A^\prime$ to be $A^\prime$-linear and $\nu\colon I/I^2\to R$ be $R$-linear where $\nu\circ\iota=q\circ\nu^\prime$, $\xi^\prime:=\nu^\prime[2]\circ\theta_{A^\prime/A}$, and $\xi:=\nu[2]\circ\theta_{R/A}$.
	For every $M\in D(R)$, the restriction of scalars of $\xi\otimes_R^{\mathbf{L}}M$ agrees with $\xi^\prime\otimes_{A^\prime}^{\mathbf{L}}M$ in $D(A^\prime)$.
\end{lemma}

\begin{proof}
	By restriction of scalars, $\xi\colon R\to R[2]$ corresponds to a morphism in $D(A^\prime\otimes_k A^\prime)$.
	By \Cref{lem:theta_functorial}\eqref{lem:theta_functorial_target} and the hypothesis,
	\begin{displaymath}
		\begin{aligned}
			\xi\circ q
			&=\nu[2]\circ\theta_{R/A}\circ q
			=(\nu\circ\iota)[2]\circ\theta_{A^\prime/A}\\
			&=(q\circ\nu^\prime)[2]\circ\theta_{A^\prime/A}
			=q[2]\circ\xi^\prime
		\end{aligned}
	\end{displaymath}
	in $D(A^\prime\otimes_k A^\prime)$.
	By tensoring over the right $A^\prime$-action with $M$, we obtain a commutative diagram in $D(A^\prime)$,
	\begin{displaymath}
		\begin{tikzcd}[column sep=huge]
			M \arrow[r,"\xi^\prime\otimes_{A^\prime}^{\mathbf{L}}M"] \arrow[d,"\eta"'] & M[2] \arrow[d,"{\eta[2]}"] \\
			R\otimes_{A^\prime}^{\mathbf{L}}M \arrow[r,"{\xi\otimes_R^{\mathbf{L}}(R\otimes_{A^\prime}^{\mathbf{L}}M)}"'] & (R\otimes_{A^\prime}^{\mathbf{L}}M)[2].
		\end{tikzcd}
	\end{displaymath}
	Here we use $A^\prime\otimes_{A^\prime}^{\mathbf{L}}M\cong M$, whereas the vertical arrows are obtained by tensoring $q$ with $M$.
	Hence, $\eta$ is the unit of the adjunction between derived extension of scalars $D(A^\prime)\to D(R)$ and restriction of scalars.
	Note that the lower arrow is obtained by tensoring $\xi$ over $A^\prime$ with $M$.
	For every $P\in D(R\otimes_k R)$, associativity of derived tensor products gives a natural isomorphism
	\begin{displaymath}
		P\otimes_{A^\prime}^{\mathbf{L}}M
		\cong
		P\otimes_R^{\mathbf{L}}(R\otimes_{A^\prime}^{\mathbf{L}}M).
	\end{displaymath}
	Here the left-hand side uses the right $A^\prime$-action obtained by restriction of scalars.
	Applying this isomorphism to the morphism $\xi\colon R\to R[2]$ identifies the lower arrow with the indicated action over $R$.

	Denote by $\epsilon\colon R\otimes_{A^\prime}^{\mathbf{L}}M\to M$ the counit in $D(R)$.
	After restriction to $D(A^\prime)$, the triangle identity gives $\epsilon\circ\eta=\operatorname{id}_M$.
	Since $\xi\otimes_R^{\mathbf{L}}(-)$ is natural with respect to the morphism $\epsilon$ in $D(R)$, $(\xi\otimes_R^{\mathbf{L}}M)\circ\epsilon=\epsilon[2]\circ(\xi\otimes_R^{\mathbf{L}}(R\otimes_{A^\prime}^{\mathbf{L}}M))$.
	Hence, in $D(A^\prime)$,
	\begin{displaymath}
		\begin{aligned}
			\xi\otimes_R^{\mathbf{L}}M
			&=(\xi\otimes_R^{\mathbf{L}}M)\circ\epsilon\circ\eta\\
			&=\epsilon[2]\circ(\xi\otimes_R^{\mathbf{L}}(R\otimes_{A^\prime}^{\mathbf{L}}M))\circ\eta\\
			&=\epsilon[2]\circ\eta[2]\circ(\xi^\prime\otimes_{A^\prime}^{\mathbf{L}}M)\\
			&=\xi^\prime\otimes_{A^\prime}^{\mathbf{L}}M.
		\end{aligned}
	\end{displaymath}
	This completes the proof.
\end{proof}

\begin{theorem}
	\label{thm:finite_generation}
	Let $B$ be a regular finite type $k$-algebra.
	Suppose $f_1,\ldots,f_c$ is a regular sequence in $B$.
	Set $R:=B/(f_1,\ldots,f_c)$.
	There exist $\chi_1,\ldots,\chi_c\in\operatorname{Ext}^2_{R\otimes_k R}(R,R)$ such that for all $M,N\in D^b_{\operatorname{coh}}(R)$, the graded module $\oplus_{n\in\mathbb{Z}}\operatorname{Ext}^n_R(M,N)$ is finitely generated over the polynomial ring $R[t_1,\ldots,t_c]$ where each formal variable $t_i$ has degree two and acts via $\chi_i\otimes_R^{\mathbf{L}}-$.
\end{theorem}

\begin{proof}
	For $0\leq j\leq c$, set $I_j:=(f_1,\ldots,f_j)$ and $R_j:=B/I_j$.
	Then $f_1,\ldots,f_j$ is a regular sequence in $B$.
	Moreover, for $j\geq 1$, the image of $f_j$ in $R_{j-1}$ is a nonzerodivisor and $R_j$ is the quotient of $R_{j-1}$ by the ideal it generates.
	A regular sequence is quasi-regular \cite[\href{https://stacks.math.columbia.edu/tag/00LN}{Tag 00LN}]{stacks-project}.
	Hence, $I_j/I_j^2$ is a free $R_j$-module with basis given by the classes of $f_1,\ldots,f_j$ \cite[\href{https://stacks.math.columbia.edu/tag/061P}{Tag 061P}]{stacks-project}.
	Denote by $\nu_{j,1},\ldots,\nu_{j,j}\colon I_j/I_j^2\to R_j$ the dual basis.
	Set $\chi_{j,i}:=\nu_{j,i}[2]\circ\theta_{R_j/B}$ and $\chi_i:=\chi_{c,i}$.
	We prove by induction on $j$ that for all $M,N\in D^b_{\operatorname{coh}}(R_j)$, the graded module $\oplus_{n\in\mathbb{Z}}\operatorname{Ext}^n_{R_j}(M,N)$ is finitely generated over $R_j[t_1,\ldots,t_j]$ where $t_i$ acts via $\chi_{j,i}$ and has degree two.
	The case $j=c$ is the desired claim.

	For $j=0$, the ring $B$ is regular and of finite Krull dimension.
	Hence, by \cite[\href{https://stacks.math.columbia.edu/tag/00OE}{Tag 00OE}]{stacks-project}, $B$ has finite global dimension.
	Thus, every object of $D^b_{\operatorname{coh}}(B)$ is isomorphic to a bounded complex of finite projective $B$-modules.
	It follows that each $\operatorname{Ext}^n_B(M,N)$ is a finite $B$-module and $\operatorname{Ext}^n_B(M,N)=0$ for $|n|\gg0$.
	Consequently, $\oplus_{n\in\mathbb{Z}}\operatorname{Ext}^n_B(M,N)$ is a finite $B$-module.

	Pick $j\geq1$.
	Choose $M,N\in D^b_{\operatorname{coh}}(R_j)$.
	As $R_j$ is a quotient of $R_{j-1}$, these are objects of $D^b_{\operatorname{coh}}(R_{j-1})$.
	Consider the restriction of scalars morphism
	\begin{displaymath}
		\rho\colon \bigoplus_{n\in\mathbb{Z}}\operatorname{Ext}^n_{R_j}(M,N)
		\to\bigoplus_{n\in\mathbb{Z}}\operatorname{Ext}^n_{R_{j-1}}(M,N).
	\end{displaymath}
	By induction, the target is a finitely generated module over $R_{j-1}[t_1,\ldots,t_{j-1}]$.
	Here $t_i$ acts via $\chi_{j-1,i}$.

	We first show that $\rho$ is compatible with the actions of $t_1,\ldots,t_{j-1}$.
	For $i<j$, let $\iota\colon I_{j-1}/I_{j-1}^2\to I_j/I_j^2$ be the natural morphism and $q\colon R_{j-1}\to R_j$ the quotient morphism.
	Note that $\nu_{j,i}\circ\iota$ and $q\circ\nu_{j-1,i}$ send the class of $f_h$ to $1$ if $h=i$, and to $0$ if $h\neq i$ for $1\leq h\leq j-1$.
	Since these classes form a basis of $I_{j-1}/I_{j-1}^2$, $\nu_{j,i}\circ\iota=q\circ\nu_{j-1,i}$.
	Hence, \Cref{lem:restriction} applies to $B\to R_{j-1}\to R_j$ with the linear morphisms $\nu_{j-1,i}$ and $\nu_{j,i}$.
	It shows that the restriction of scalars of $\chi_{j,i}\otimes_{R_j}^{\mathbf{L}}M$ is $\chi_{j-1,i}\otimes_{R_{j-1}}^{\mathbf{L}}M$.
	As $\rho$ is compatible with compositions and shifts,
	\begin{displaymath}
		\rho(t_i\cdot u)=t_i\cdot\rho(u)
	\end{displaymath}
	for every $u$ in the source and $i<j$.
	Moreover, $\rho$ is $R_{j-1}$-linear where $R_{j-1}$ acts on the source through $q$.
	Consequently, $\operatorname{im}(\rho)$ is a graded $R_{j-1}[t_1,\ldots,t_{j-1}]$-submodule of the finitely generated target.
	As $R_{j-1}[t_1,\ldots,t_{j-1}]$ is Noetherian, there exist finitely many homogeneous generators of $\operatorname{im}(\rho)$ and homogeneous lifts $e_1,\ldots,e_r$ of them to the source.

	Next, we identify the kernel of $\rho$.
	Consider the surjections $B\to R_{j-1}\to R_j$.
	The kernel of $R_{j-1}\to R_j$ is the ideal $(f_j)$ of $R_{j-1}$ generated by the image of $f_j$ (which is a nonzerodivisor).
	The conormal morphism $I_j/I_j^2\to(f_j)/(f_j)^2$ sends the classes of $f_i$ to zero for $i<j$ and that of $f_j$ to its own class.
	Hence, its composition with the morphism $(f_j)/(f_j)^2\to R_j$ sending the class of $f_j$ to $1$ is $\nu_{j,j}$.
	By \Cref{lem:theta_functorial}\eqref{lem:theta_functorial_base}, $\chi_{j,j}$ is the hypersurface operator of \Cref{lem:hypersurface} for the nonzerodivisor $f_j$ in $R_{j-1}$.
	The exact sequence of \Cref{lem:hypersurface} in each degree gives
	\begin{displaymath}
		\ker(\rho)=\chi_{j,j}\cdot\bigoplus_{n\in\mathbb{Z}}\operatorname{Ext}^n_{R_j}(M,N).
	\end{displaymath}

	Lastly, we check that $e_1,\ldots,e_r$ generate the source over $R_j[t_1,\ldots,t_j]$.
	Choose $n_0\in\mathbb{Z}$ such that $\operatorname{Ext}^n_{R_j}(M,N)=0$ for $n<n_0$.
	This exists because $M$ and $N$ have bounded cohomology.
	We prove by induction on $n$ that every homogeneous element of degree $n$ of the source is an $R_j[t_1,\ldots,t_j]$-linear combination of $e_1,\ldots,e_r$.
	There is nothing to prove for $n<n_0$.
	Let $e$ be a homogeneous element of degree $n\geq n_0$ in the source.
	We can express $\rho(e)$ as a combination of the $\rho(e_i)$ with homogeneous coefficients in $R_{j-1}[t_1,\ldots,t_{j-1}]$.
	Applying $q$ to these coefficients gives elements of $R_j[t_1,\ldots,t_{j-1}]$.
	After subtracting the corresponding combination of the $e_i$ from $e$, the difference is homogeneous of degree $n$ and lies in $\ker(\rho)$.
	Hence, this difference is $t_j$ times an element of degree $n-2$.
	By the induction hypothesis, the latter is a combination of $e_1,\ldots,e_r$, and so is $e$.
	Consequently, $e_1,\ldots,e_r$ generate the source over $R_j[t_1,\ldots,t_j]$.
\end{proof}

\begin{remark}
	\label{rem:operators}
	\Cref{thm:finite_generation} is a version of \cite[Theorem 3.1]{Gulliksen:1974}. 
	See also \cite{Eisenbud:1980}, \cite[Theorem 4.5]{Avramov/Grayson:2002}, \cite[\S 7]{Snashall/Solberg:2004}, and \cite[Theorems 3.9 and 4.1]{Alvite/Majadas:2024}.
\end{remark}

\section{Global growth}
\label{sec:global}
Let $k$ be a field.

\begin{notation}
	Let $T$ be a Noetherian scheme.
	Choose some $\mathcal{V}\in \operatorname{coh}(T)$.
	The symmetric algebra
	\begin{displaymath}
		\operatorname{Sym}_{\mathcal{O}_T}(\mathcal{V})
		=\bigoplus_{m\geq0}\operatorname{Sym}_{\mathcal{O}_T}^m(\mathcal{V})
	\end{displaymath}
	is a quasi-coherent graded $\mathcal{O}_T$-algebra of finite type.
	In particular, it is generated by $\mathcal{V}$ in degree one.
	By \cite[Tags \href{https://stacks.math.columbia.edu/tag/00DM}{00DM} and \href{https://stacks.math.columbia.edu/tag/01CF}{01CF}]{stacks-project}, each graded piece is coherent and its formation commutes with pullback.
	Recall that a graded $\operatorname{Sym}_{\mathcal{O}_T}(\mathcal{V})$-module $\mathcal{M}=\oplus_{m\in\mathbb{Z}}\mathcal{M}_m$ is \textbf{locally finitely generated} if every point has an affine open neighborhood on which there is a surjection $\oplus_{j=1}^r\operatorname{Sym}_{\mathcal{O}_T}(\mathcal{V})(-d_j)\to\mathcal{M}$ for some integers $d_1,\ldots,d_r$, where $\operatorname{Sym}_{\mathcal{O}_T}(\mathcal{V})(-d)_m=\operatorname{Sym}_{\mathcal{O}_T}^{m-d}(\mathcal{V})$, with negative symmetric powers understood to be zero.
	See \cite[\href{https://stacks.math.columbia.edu/tag/00JL}{Tag 00JL}]{stacks-project}.
\end{notation}

\begin{lemma}
	\label{lem:global_hoch}
	Let $X$ be a proper $k$-scheme.
	Denote by $\Delta\colon X\to X\times_k X$ the diagonal.
	There exists a coherent $\mathcal{O}_X$-module $\mathcal{V}$ together with a canonical isomorphism
	\begin{displaymath}
		\mathbf{R}\Delta_\ast\mathcal{V}
		\cong\operatorname{\mathcal{E}\! \mathit{xt}}^2(\mathbf{R}\Delta_\ast\mathcal{O}_X,\mathbf{R}\Delta_\ast\mathcal{O}_X).
	\end{displaymath}
	Here the right-hand side is formed with the internal Hom of $D(X\times_k X)$.
	For every affine open $U=\operatorname{Spec}(R)$ of $X$, there exists an isomorphism
	\begin{equation}
		\label{eq:local_hoch}
		\Gamma(U,\mathcal{V})\cong\operatorname{Ext}_{R\otimes_k R}^2(R,R)
	\end{equation}
	which is compatible with restriction to principal open subsets.
	For every $E,F\in D^b_{\operatorname{coh}}(X)$, the graded $\mathcal{O}_X$-module $\oplus_{q\in\mathbb{Z}}\operatorname{\mathcal{E}\! \mathit{xt}}^q(E,F)$ is a graded module over $\operatorname{Sym}_{\mathcal{O}_X}(\mathcal{V})$ where $\mathcal{V}$ is placed in degree two.
\end{lemma}

\begin{proof}
	Since $X$ is separated over $k$, $\Delta$ is a closed immersion.
	In particular, $\mathbf{R}\Delta_\ast\mathcal{O}_X\cong\Delta_\ast\mathcal{O}_X$ is a coherent module on the Noetherian scheme $X\times_k X$ \cite[\href{https://stacks.math.columbia.edu/tag/0G9R}{Tag 0G9R}]{stacks-project}.
	By \cite[\href{https://stacks.math.columbia.edu/tag/0D0C}{Tag 0D0C}]{stacks-project}, $\operatorname{\mathcal{E}\! \mathit{xt}}^2(\mathbf{R}\Delta_\ast\mathcal{O}_X,\mathbf{R}\Delta_\ast\mathcal{O}_X)$ is coherent.
	Moreover, it is annihilated by the ideal sheaf of the diagonal.
	Indeed, on an affine open $\operatorname{Spec}(S)$ of $X\times_k X$ where the diagonal is cut out by an ideal $J\subseteq S$, \eqref{eq:affine_sheaf_ext} identifies this sheaf with the one associated to $\operatorname{Ext}^2_S(S/J,S/J)$.
	The latter is computed by the complex of homomorphisms from a resolution of $S/J$ by finite free $S$-modules into $S/J$ \cite[\href{https://stacks.math.columbia.edu/tag/0A66}{Tag 0A66}]{stacks-project}.
	Since each term of this complex is a finite direct sum of copies of $S/J$, its cohomology is annihilated by $J$.
	By \cite[\href{https://stacks.math.columbia.edu/tag/01QY}{Tag 01QY}]{stacks-project}, we may take
	\begin{displaymath}
		\mathcal{V}:=\Delta^\ast\operatorname{\mathcal{E}\! \mathit{xt}}^2(\mathbf{R}\Delta_\ast\mathcal{O}_X,\mathbf{R}\Delta_\ast\mathcal{O}_X).
	\end{displaymath}
	Here $\Delta^\ast$ is the ordinary pullback of modules. 
	This is coherent, and the adjunction morphism from the Ext sheaf to $\Delta_\ast\mathcal{V}\cong\mathbf{R}\Delta_\ast\mathcal{V}$ is an isomorphism.

	Pick an affine open subscheme $U=\operatorname{Spec}(R)$ of $X$.
	Then $U\times_k U=\operatorname{Spec}(R\otimes_k R)$ is an affine open of $X\times_k X$ whose preimage under $\Delta$ is $U$.
	Hence, the restriction of $\mathbf{R}\Delta_\ast\mathcal{O}_X$ to $U\times_k U$ is the sheaf associated to the diagonal $R\otimes_k R$-module $R$.
	By \eqref{eq:affine_sheaf_ext}, the restriction of $\mathbf{R}\Delta_\ast\mathcal{V}$ to $U\times_k U$ is the sheaf associated to $\operatorname{Ext}_{R\otimes_k R}^2(R,R)$.
	By taking global sections, \eqref{eq:local_hoch} follows.
	Under this isomorphism, the $R$-module structure on $\Gamma(U,\mathcal{V})$ is the one for which both factors of $R\otimes_k R$ act in the same way.

	Choose $s\in R$.
	The principal open subset $D(s)\subseteq U$ satisfies $D(s)\times_k D(s)=\operatorname{Spec}(R_s\otimes_k R_s)$.
	In particular, this is the principal open subset of $\operatorname{Spec}(R\otimes_k R)$ defined by $s\otimes s$.
	As $R\otimes_k R$ is Noetherian and $R$ is a finite module over it, \cite[\href{https://stacks.math.columbia.edu/tag/0A6A}{Tag 0A6A}]{stacks-project} shows that localization at $s\otimes s$ yields
	\begin{displaymath}
		\operatorname{Ext}_{R\otimes_k R}^2(R,R)\otimes_{R\otimes_k R}(R_s\otimes_k R_s)
		\cong\operatorname{Ext}_{R_s\otimes_k R_s}^2(R_s,R_s).
	\end{displaymath}
	Since the kernel of $R\otimes_k R\to R$ annihilates the Ext module on the left, $s\otimes s$ acts on it as $s^2$.
	Thus, the left-hand side is $\operatorname{Ext}_{R\otimes_k R}^2(R,R)\otimes_R R_s$.
	Consequently, the isomorphism \eqref{eq:local_hoch} for $D(s)$ agrees with the restriction of the one for $U$.

	Choose $E,F\in D^b_{\operatorname{coh}}(X)$.
	On each affine open $U=\operatorname{Spec}(R)$, \eqref{eq:affine_sheaf_ext} identifies the restriction of $\oplus_{q\in\mathbb{Z}}\operatorname{\mathcal{E}\! \mathit{xt}}^q(E,F)$ with the sheaf associated to $\oplus_{q\in\mathbb{Z}}\operatorname{Ext}^q_R(E_U,F_U)$.
	By \Cref{lem:central} and \eqref{eq:local_hoch}, the latter is a graded module over $\operatorname{Sym}_R(\Gamma(U,\mathcal{V}))$.
	By passing to associated sheaves, this defines a graded action of $\operatorname{Sym}_{\mathcal{O}_U}(\mathcal{V}|_U)$ on $\oplus_{q\in\mathbb{Z}}\operatorname{\mathcal{E}\! \mathit{xt}}^q(E,F)|_U$.

	Now we check that these actions are compatible with restriction to $D(s)$ for $s\in R$.
	Let $\xi\in\operatorname{Ext}_{R\otimes_k R}^2(R,R)$ and $M\in D(R)$.
	For any $P\in D(R\otimes_k R)$, the localization at $s\otimes s$ is identified with $R_s\otimes_R^{\mathbf{L}}P\otimes_R^{\mathbf{L}}R_s$ in $D(R_s\otimes_k R_s)$.
	Associativity gives a natural isomorphism in $D(R_s)$,
	\begin{displaymath}
		\begin{aligned}
			&(R_s\otimes_R^{\mathbf{L}}P\otimes_R^{\mathbf{L}}R_s)\otimes_{R_s}^{\mathbf{L}}(R_s\otimes_R^{\mathbf{L}}M)\\
			&\qquad\cong R_s\otimes_R^{\mathbf{L}}P\otimes_R^{\mathbf{L}}R_s\otimes_R^{\mathbf{L}}M.
		\end{aligned}
	\end{displaymath}
	The localization morphism from $R_s\otimes_R^{\mathbf{L}}P\otimes_R^{\mathbf{L}}M$ to the right-hand side is an isomorphism for $P=R$ and $P=R[2]$.
	Indeed, $R_s\otimes_R^{\mathbf{L}}R_s\cong R_s$.
	By naturality with respect to $\xi\colon R\to R[2]$, the localization of $\xi\otimes_R^{\mathbf{L}}M$ agrees with the action of the localized Hochschild class on $R_s\otimes_R^{\mathbf{L}}M$.
	These identifications are compatible with compositions and shifts.
	Together with localization of Ext for $E_U,F_U\in D^b_{\operatorname{coh}}(R)$, this shows that the action on $U$ restricts to the action on $D(s)$.

	Lastly, the intersection of two affine opens of $X$ is covered by open subschemes that are principal in both.
	On such an open subscheme, both actions restrict to the action attached to it.
	Hence, the local actions agree on overlaps and glue to the asserted graded action of the symmetric algebra.
\end{proof}

\begin{proposition}
	\label{prop:coherent_over_sym}
	Let $X$ be a proper $k$-scheme.
	Denote by $\mathcal{V}$ the coherent $\mathcal{O}_X$-module of \Cref{lem:global_hoch}.
	Pick $E,F\in D^b_{\operatorname{coh}}(X)$.
	Suppose that $\mathcal{O}_{X,x}$ is a complete intersection for every closed point $x$ of $\operatorname{Supp}(E)$.
	Then $\oplus_{q\in\mathbb{Z}}\operatorname{\mathcal{E}\! \mathit{xt}}^q(E,F)$ is locally finitely generated over $\operatorname{Sym}_{\mathcal{O}_X}(\mathcal{V})$ where $\mathcal{V}$ is placed in degree two.
\end{proposition}

\begin{proof}
	We have to find, for every point of $X$, an affine open neighborhood on which the graded module is finitely generated.
	Recall that $\operatorname{Supp}(E)$ is closed.
	Indeed, it is a finite union of supports of coherent modules.
	By \Cref{sec:prelim_spectral_sequence}, $\operatorname{\mathcal{E}\! \mathit{xt}}^q(E,F)$ vanishes on the open complement of $\operatorname{Supp}(E)$.
	Hence, there is nothing to prove for points of this open subset.

	Choose $y\in\operatorname{Supp}(E)$.
	Since $X$ is quasi-compact, $y$ specializes to a closed point $x$ of $X$.
	As $\operatorname{Supp}(E)$ is closed, $x\in\operatorname{Supp}(E)$.
	By hypothesis, $\mathcal{O}_{X,x}$ is a complete intersection.
	By \Cref{sec:prelim_lci}, $x$ has an affine open neighborhood $U=\operatorname{Spec}(R)$ with $R\cong B/(f_1,\ldots,f_c)$ as in \Cref{thm:finite_generation}.
	Hence, $y\in U$ because an open subset containing a point also contains every generization of that point.

	For the open immersion $j\colon U\to X$, \Cref{sec:prelim_affine_passage} gives us the notation $E_U=\mathbf{R}\Gamma(U,\mathbf{L}j^\ast E)$ and $F_U=\mathbf{R}\Gamma(U,\mathbf{L}j^\ast F)$.
	These objects belong to $D^b_{\operatorname{coh}}(R)$.
	By \eqref{eq:affine_sheaf_ext}, the restriction of $\oplus_{q\in\mathbb{Z}}\operatorname{\mathcal{E}\! \mathit{xt}}^q(E,F)$ to $U$ is the graded sheaf associated to $\oplus_{q\in\mathbb{Z}}\operatorname{Ext}_R^q(E_U,F_U)$.
	By \Cref{thm:finite_generation}, finitely many homogeneous elements generate this graded module over a polynomial ring $R[t_1,\ldots,t_c]$ whose degree two variables act through $\chi_1,\ldots,\chi_c\in\operatorname{Ext}_{R\otimes_k R}^2(R,R)$.
	Here each $\chi_i$ corresponds by \eqref{eq:local_hoch} to a section of $\mathcal{V}$ on $U$, and its action is the one constructed in \Cref{lem:global_hoch}.
	Thus, the action of the polynomial ring factors through the $R$-algebra morphism $R[t_1,\ldots,t_c]\to\operatorname{Sym}_R(\Gamma(U,\mathcal{V}))$ sending $t_i$ to $\chi_i$.
	Hence, the same elements generate the module over the full symmetric algebra $\operatorname{Sym}_R(\Gamma(U,\mathcal{V}))$.
	As passing to associated sheaves is exact, this gives the required finite generation over $\operatorname{Sym}_{\mathcal{O}_U}(\mathcal{V}|_U)$.
\end{proof}

\begin{lemma}
	\label{lem:proper_field_estimates_cohomology}
	Consider a proper $k$-scheme $X$.
	Suppose $\mathcal{L}$ is an invertible $\mathcal{O}_X$-module and
	$E\in D^b_{\operatorname{coh}}(X)$ satisfies
	$\dim\operatorname{Supp}(E)\leq d$ for some integer $d\geq 0$.
	Then, for every $i\in\mathbb{Z}$,
	\begin{displaymath}
		\dim_k H^i(X,E\otimes_{\mathcal{O}_X}^{\mathbf{L}}\mathcal{L}^{\otimes m})
		=O(m^d)
	\end{displaymath}
	as $m\to\infty$.
\end{lemma}

\begin{proof}
	This is a version of \cite[Lemma 2.1]{Li:2026}, which loc.\ cit.\ proves for $D^b(\operatorname{coh}(X))$.
	Instead, we spell out the details for $D^b_{\operatorname{coh}}(X)$.
	We first prove the claim for a coherent $\mathcal{O}_X$-module $F$ with $\dim\operatorname{Supp}(F)\leq d$.
	If $F\cong 0$, then there is nothing to prove.
	Hence, we may assume $F$ is nonzero.
	By flat base change \cite[\href{https://stacks.math.columbia.edu/tag/02KH}{Tag 02KH}]{stacks-project}, we may extend scalars to an algebraic closure of $k$ before choosing a filtration of $F$.
	Indeed, the dimensions of the cohomology groups over the respective base fields are unchanged, and the dimension of the support of $F$ is preserved under extension of the base field.
	Hence, for the coherent module case, we may assume that $k$ is algebraically closed.
	By \cite[\href{https://stacks.math.columbia.edu/tag/01YF}{Tag 01YF}]{stacks-project}, there exists a finite filtration of $F$ such that each successive quotient is isomorphic to $(i_j)_\ast\mathcal{I}_j$
	where $i_j\colon Z_j\to X$ is an integral closed subscheme and
	$\mathcal{I}_j\subseteq\mathcal{O}_{Z_j}$ is a nonzero ideal sheaf.
	As the support of each quotient is contained in $\operatorname{Supp}(F)$, it follows that $\dim Z_j\leq d$.
	Since each $Z_j$ is integral, there exists a Cartier divisor $D_j$ on $Z_j$ such that
	\begin{displaymath}
		i_j^\ast\mathcal{L}\cong\mathcal{O}_{Z_j}(D_j).
	\end{displaymath}
	See e.g.\ \cite[Proposition 11.27]{Gortz/Wedhorn:2020}.
	By \cite[Example 1.2.33, Remarks 1.2.37 and 1.2.38]{Lazarsfeld:2004},
	\begin{displaymath}
		\dim_k H^p(Z_j,\mathcal{I}_j\otimes_{\mathcal{O}_{Z_j}}
		\mathcal{O}_{Z_j}(mD_j))
		=O(m^{\dim Z_j})
	\end{displaymath}
	for every $p\in\mathbb{Z}$.
	Indeed, each $Z_j$ is proper over $k$, being a closed subscheme of $X$.
	As $i_j$ is a closed immersion, projection formula and the vanishing of its higher direct images give
	\begin{displaymath}
		H^p(X,(i_j)_\ast\mathcal{I}_j \otimes_{\mathcal{O}_X}\mathcal{L}^{\otimes m})
		\cong H^p(Z_j,\mathcal{I}_j\otimes_{\mathcal{O}_{Z_j}} \mathcal{O}_{Z_j}(mD_j)).
	\end{displaymath}
	Hence, the cohomology of every successive quotient in the filtration
	has dimension $O(m^d)$.
	Since $\mathcal{L}$ is invertible, tensoring the filtration with $\mathcal{L}^{\otimes m}$ preserves exactness.
	By the associated long exact sequences in cohomology,
	\begin{displaymath}
		\dim_k H^p(X,F\otimes_{\mathcal{O}_X}
		\mathcal{L}^{\otimes m})=O(m^d)
	\end{displaymath}
	for every $p\in\mathbb{Z}$.

	We now prove the claim for $E\in D^b_{\operatorname{coh}}(X)$.
	We work directly with the standard truncations of $E$ (recall that the natural functor $D^b(\operatorname{coh}(X))\to D^b_{\operatorname{coh}}(X)$ is an equivalence \cite[\href{https://stacks.math.columbia.edu/tag/0FDB}{Tag 0FDB}]{stacks-project}).
	Choose integers $a\leq b$ such that $\mathcal{H}^q(E)=0$ for $q\not\in [a,b]\cap \mathbb{Z}$.
	For every $q\in\mathbb{Z}$, there exists a standard truncation triangle
	\begin{displaymath}
		\tau^{\leq q-1}E
		\to\tau^{\leq q}E
		\to\mathcal{H}^q(E)[-q]
		\to(\tau^{\leq q-1}E)[1].
	\end{displaymath}
	As $\mathcal{L}$ is invertible, tensoring this distinguished triangle with $\mathcal{L}^{\otimes m}$ and applying $\mathbf{R}\Gamma(X,-)$ yields a distinguished triangle.
	Its long exact sequence in cohomology gives
	\begin{displaymath}
		\begin{aligned}
			&\dim_k H^i(X,\tau^{\leq q}E \otimes_{\mathcal{O}_X}^{\mathbf{L}}\mathcal{L}^{\otimes m})
			\\&\leq \dim_k H^i(X,\tau^{\leq q-1}E
			\otimes_{\mathcal{O}_X}^{\mathbf{L}}\mathcal{L}^{\otimes m}) + \dim_k H^{i-q}(X,\mathcal{H}^q(E) \otimes_{\mathcal{O}_X}\mathcal{L}^{\otimes m}).
		\end{aligned}
	\end{displaymath}
	Note that $\tau^{\leq a-1}E=0$ and $\tau^{\leq b}E\cong E$.
	Hence, by iterating this inequality,
	\begin{displaymath}
		\begin{aligned}
			&\dim_k H^i(X,E
			\otimes_{\mathcal{O}_X}^{\mathbf{L}}\mathcal{L}^{\otimes m})
			\\&\qquad\leq
			\sum_{q=a}^b
			\dim_k H^{i-q}(X,\mathcal{H}^q(E)
			\otimes_{\mathcal{O}_X}\mathcal{L}^{\otimes m}).
		\end{aligned}
	\end{displaymath}
	For every $q$, $\mathcal{H}^q(E)$ has support of dimension at most $d$.
	By the coherent $\mathcal{O}_X$-module case, each summand is $O(m^d)$.
	Therefore, the desired claim follows.
\end{proof}

\begin{theorem}
	\label{thm:global_growth}
	Let $X$ be a proper scheme over $k$.
	Choose $E,F\in D^b_{\operatorname{coh}}(X)$.
	Suppose that $\mathcal{O}_{X,x}$ is a complete intersection for every closed point $x$ of $\operatorname{Supp}(E)$.
	Then $\{\dim_k\operatorname{Hom}(E,F[n])\}_{n\geq 0}$ has polynomial growth.
\end{theorem}

\begin{proof}
	Denote by $\mathcal{V}$ the coherent $\mathcal{O}_X$-module of \Cref{lem:global_hoch}.
	Fix $e\in\{0,1\}$.
	Set $\mathcal{M}:=\oplus_{m\in\mathbb{Z}}\mathcal{M}_m$ and $\mathcal{M}_m:=\operatorname{\mathcal{E}\! \mathit{xt}}^{2m+e}(E,F)$.
	Place $\mathcal{V}$ in degree one in $\operatorname{Sym}_{\mathcal{O}_X}(\mathcal{V})$.

	The action in \Cref{lem:global_hoch} raises the degree of an Ext sheaf by two.
	Hence, it preserves parity and ensures that $\mathcal{M}$ is a graded $\operatorname{Sym}_{\mathcal{O}_X}(\mathcal{V})$-module.
	Moreover, on any affine open on which the full Ext module is finitely generated, a finite collection of homogeneous generators of the same parity as $e$ generates $\mathcal{M}$.
	Hence, by \Cref{prop:coherent_over_sym}, $\mathcal{M}$ is a locally finitely generated graded $\operatorname{Sym}_{\mathcal{O}_X}(\mathcal{V})$-module.
	By \Cref{sec:prelim_spectral_sequence}, each $\mathcal{M}_m$ is coherent and $\mathcal{M}_m=0$ for $m\ll0$.

	Consider $\pi\colon \operatorname{Proj}_X(\operatorname{Sym}_{\mathcal{O}_X}(\mathcal{V}))\to X$.
	Since $\operatorname{Sym}_{\mathcal{O}_X}(\mathcal{V})$ is generated in degree one by the coherent module $\mathcal{V}$, \cite[\href{https://stacks.math.columbia.edu/tag/0B3U}{Tag 0B3U}]{stacks-project} implies $\pi$ is projective.
	Hence, $\operatorname{Proj}_X(\operatorname{Sym}_{\mathcal{O}_X}(\mathcal{V}))$ is proper over $k$.
	Let $\widetilde{\mathcal{M}}$ be the quasi-coherent sheaf on $\operatorname{Proj}_X(\operatorname{Sym}_{\mathcal{O}_X}(\mathcal{V}))$ associated to $\mathcal{M}$ by the relative Proj construction.
	See \cite[\href{https://stacks.math.columbia.edu/tag/01O5}{Tag 01O5}]{stacks-project}.
	As $\operatorname{Sym}_{\mathcal{O}_X}(\mathcal{V})$ is generated in degree one, the twisting sheaf $\mathcal{O}_{\operatorname{Proj}_X(\operatorname{Sym}_{\mathcal{O}_X}(\mathcal{V}))}(1)$ is invertible.
	Moreover, the twist $\widetilde{\mathcal{M}}(m)$ is the sheaf associated to the shifted module $\mathcal{M}(m)$.
	See \cite[\href{https://stacks.math.columbia.edu/tag/01MT}{Tag 01MT}]{stacks-project}.
	The sheaf $\widetilde{\mathcal{M}}$ is coherent.
	Indeed, the construction is exact, and so over an affine open of $X$ on which $\mathcal{M}$ is finitely generated, $\widetilde{\mathcal{M}}$ is a quotient of a finite direct sum of invertible modules of the form $\mathcal{O}_{\operatorname{Proj}_X(\operatorname{Sym}_{\mathcal{O}_X}(\mathcal{V}))}(-d_j)$.

	We compare $\mathcal{M}_m$ with the direct images of $\widetilde{\mathcal{M}}(m)$.
	Suppose $U=\operatorname{Spec}(R)$ is an affine open of $X$ for which $\mathcal{M}$ is finitely generated.
	Then $\pi^{-1}(U)$ is the Proj of the graded ring $\operatorname{Sym}_R(\Gamma(U,\mathcal{V}))$, whose degree zero part $R$ is Noetherian and which is generated by finitely many elements of degree one.
	Moreover, $\Gamma(U,\mathcal{M})$ is a finite graded module over this ring.
	By \cite[\href{https://stacks.math.columbia.edu/tag/0AG7}{Tag 0AG7}]{stacks-project}, the canonical morphisms $\Gamma(U,\mathcal{M}_m)\to\Gamma(\pi^{-1}(U),\widetilde{\mathcal{M}}(m))$ are isomorphisms for $m\gg0$.
	As $X$ is covered by finitely many such affine opens, there exists a uniform bound on $m$.
	Hence, the canonical morphisms $\mathcal{M}_m\to\pi_\ast\widetilde{\mathcal{M}}(m)$ are isomorphisms for $m\gg0$.

	Next, $\mathcal{O}_{\operatorname{Proj}_X(\operatorname{Sym}_{\mathcal{O}_X}(\mathcal{V}))}(1)$ is relatively ample for $\pi$.
	Indeed, over an affine open of $X$ as above, the preimage in $\operatorname{Proj}_X(\operatorname{Sym}_{\mathcal{O}_X}(\mathcal{V}))$ is covered by the affine open subsets on which a section of $\mathcal{O}_{\operatorname{Proj}_X(\operatorname{Sym}_{\mathcal{O}_X}(\mathcal{V}))}(1)$ coming from a degree one element of the graded ring does not vanish.
	See \cite[Tags \href{https://stacks.math.columbia.edu/tag/01PS}{01PS} and \href{https://stacks.math.columbia.edu/tag/01VH}{01VH}]{stacks-project}.
	By \cite[\href{https://stacks.math.columbia.edu/tag/02O1}{Tag 02O1}]{stacks-project}, $\mathbf{R}^i\pi_\ast\widetilde{\mathcal{M}}(m)=0$ for $i>0$ and $m\gg0$.
	Hence, the Leray spectral sequence \cite[\href{https://stacks.math.columbia.edu/tag/01F2}{Tag 01F2}]{stacks-project} degenerates for $m\gg0$.
	In particular, this gives
	\begin{displaymath}
		H^p(X,\mathcal{M}_m)
		\cong H^p(X,\pi_\ast\widetilde{\mathcal{M}}(m))
		\cong H^p(\operatorname{Proj}_X(\operatorname{Sym}_{\mathcal{O}_X}(\mathcal{V})),\widetilde{\mathcal{M}}(m))
	\end{displaymath}
	for every $p\in\mathbb{Z}$ and $m\gg0$.

	Choose an integer $N\geq 0$ with $\dim \operatorname{Proj}_X(\operatorname{Sym}_{\mathcal{O}_X}(\mathcal{V}))\leq N$.
	Since $\operatorname{Proj}_X(\operatorname{Sym}_{\mathcal{O}_X}(\mathcal{V}))$ is proper over $k$, \Cref{lem:proper_field_estimates_cohomology} applied to $\widetilde{\mathcal{M}}$ and $\mathcal{O}_{\operatorname{Proj}_X(\operatorname{Sym}_{\mathcal{O}_X}(\mathcal{V}))}(1)$ implies as $m\to\infty$,
	\begin{displaymath}
		\dim_k H^p(X,\operatorname{\mathcal{E}\! \mathit{xt}}^{2m+e}(E,F))
		=\dim_k H^p(\operatorname{Proj}_X(\operatorname{Sym}_{\mathcal{O}_X}(\mathcal{V})),\widetilde{\mathcal{M}}(m))
		=O(m^N).
	\end{displaymath}
	The exponent $N$ depends only on the relative Proj, not on $e$. 
	Thus, this holds with a common exponent for both values of $e$ and for the finitely many integers $0\leq p\leq\dim X$.
	Consequently, for each such $p$, as $q\to\infty$,
	\begin{displaymath}
		\dim_k H^p(X,\operatorname{\mathcal{E}\! \mathit{xt}}^{q}(E,F))=O(q^N).
	\end{displaymath}
	By \Cref{sec:prelim_spectral_sequence}, $\operatorname{Hom}(E,F[n])$ has a finite filtration whose successive quotients are subquotients of the groups $H^p(X,\operatorname{\mathcal{E}\! \mathit{xt}}^{n-p}(E,F))$ for $0\leq p\leq\dim X$.
	Hence, for $n\gg0$,
	\begin{displaymath}
		\dim_k\operatorname{Hom}(E,F[n])
		\leq\sum_{p=0}^{\dim X}\dim_k H^p\!(X,\operatorname{\mathcal{E}\! \mathit{xt}}^{n-p}(E,F))
		=O(n^N).
	\end{displaymath}
	As each $\operatorname{Hom}(E,F[n])$ is finite-dimensional (see \Cref{sec:prelim_categories}), we can enlarge the constant to account for the finitely many remaining values of $n\geq 0$.
	Consequently, the sequence has polynomial growth.
\end{proof}

\section{Proofs}
\label{sec:proofs}
\begin{proof}
	[Proof of \Cref{prop:criterion}]
	By \Cref{thm:global_growth}, $\eqref{prop:criterion_lci} \implies \eqref{prop:criterion_all}$.
	Indeed, if $X$ is a local complete intersection, then the hypothesis of \Cref{thm:global_growth} holds for every $E\in D^b_{\operatorname{coh}}(X)$.

	We show $\eqref{prop:criterion_all} \implies \eqref{prop:criterion_points}$.
	Let $x\in X$ be a closed point.
	As $i_x$ is a closed immersion, $\mathbf{R}(i_x)_\ast\mathcal{O}_{\operatorname{Spec}(\kappa(x))}$ is a coherent $\mathcal{O}_X$-module placed in degree zero.
	Hence, it belongs to $D^b_{\operatorname{coh}}(X)$, and \eqref{prop:criterion_points} is the case of \eqref{prop:criterion_all} where $E$ is this object.

	Lastly, assume \eqref{prop:criterion_points} holds.
	Let $x\in X$ be a closed point.
	By \Cref{lem:skyscraper}, the dimensions in \eqref{prop:criterion_points} are $[\kappa(x):k]$ times the Betti numbers of the residue field of $\mathcal{O}_{X,x}$.
	Hence, these Betti numbers have polynomial growth.
	By \Cref{lem:gulliksen}, $\mathcal{O}_{X,x}$ is a complete intersection.
	As this holds for every closed point, $X$ is a local complete intersection.
	See \Cref{sec:prelim_lci}.
\end{proof}

\begin{proof}
	[Proof of \Cref{thm:lci}]
	We prove that $Y_1$ being a local complete intersection implies $Y_2$ is such.
	The other case is symmetric.
	Denote the equivalence in the statement by $\Phi$.
	Choose $A\in D^b_{\operatorname{coh}}(Y_2)$.
	There exists $A^\prime\in D^b_{\operatorname{coh}}(Y_1)$ such that $\Phi(A^\prime)\cong A$.
	As $\Phi$ is exact and $k$-linear, for every $n\in\mathbb{Z}$ there exist $k$-linear isomorphisms
	\begin{displaymath}
		\operatorname{Hom}(A^\prime,A^\prime[n])\cong\operatorname{Hom}(\Phi(A^\prime),\Phi(A^\prime)[n])\cong\operatorname{Hom}(A,A[n]).
	\end{displaymath}
	As $Y_1$ is a local complete intersection, \Cref{prop:criterion} implies polynomial growth of the dimensions of $\operatorname{Hom}(A^\prime,A^\prime[n])$ for $n\geq 0$.
	Hence, the sequence $\{\dim_k\operatorname{Hom}(A,A[n])\}_{n\geq 0}$ has polynomial growth.
	Thus, by \Cref{prop:criterion}, $Y_2$ is a local complete intersection.
\end{proof}

\begin{remark}
	\label{rmk:general}
	If $Y_1$ and $Y_2$ are Fourier--Mukai partners over $k$, the corresponding integral transform induces an exact $k$-linear equivalence on the bounded derived categories with coherent cohomology.
	Hence, \Cref{thm:lci} applies, answering \Cref{q:lci} positively.
\end{remark}

\begin{proof}
	[Proof of \Cref{cor:lci_visitor}]
	By the hypothesis, there exists an exact fully faithful $k$-linear functor $D^b_{\operatorname{coh}}(Y_1) \to D^b_{\operatorname{coh}}(Y_2)$.
	Choose $A\in D^b_{\operatorname{coh}}(Y_1)$.
	As this functor is exact, it commutes with shifts.
	Hence, by full faithfulness, it induces a $k$-linear isomorphism from $\operatorname{Hom}(A,A[n])$ onto the corresponding group of morphisms from the image of $A$ to its $n$-fold shift in $D^b_{\operatorname{coh}}(Y_2)$ for every $n\in\mathbb{Z}$.
	As $Y_2$ is a local complete intersection, \Cref{prop:criterion} implies the dimensions of the latter groups form a sequence with polynomial growth.
	Thus, the sequence $\dim_k\operatorname{Hom}(A,A[n])$ has polynomial growth.
	By \Cref{prop:criterion} applied to $Y_1$, the claim follows.
\end{proof}

\begin{proof}
	[Proof of \Cref{cor:syntomic}]
	Suppose $f_1$ is syntomic.
	Since $Y_1$ and $Y_2$ are Fourier--Mukai $S$-partners, there exists
	$E\in D^b_{\operatorname{coh}}(Y_1\times_S Y_2)$
	inducing an equivalence $\Phi_E\colon D^b_{\operatorname{coh}}(Y_1) \to D^b_{\operatorname{coh}}(Y_2)$.
	By \cite[Remark 2.7]{GuisadoVillaalgordo/Lank:2026}, the kernel $E$ is relatively perfect over both factors.
	By the base change result of \cite[Theorem 1.6]{GuisadoVillaalgordo/Lank:2026}, for every $s\in S$, the induced integral transform gives a Fourier--Mukai partnership $D^b_{\operatorname{coh}}(Y_{1,s}) \to D^b_{\operatorname{coh}}(Y_{2,s})$ where $Y_{i,s}:=Y_i\times_S\operatorname{Spec}(\kappa(s))$.
	Here $Y_{1,s}$ and $Y_{2,s}$ are proper over the field $\kappa(s)$.
	Since $f_1$ is syntomic, $Y_{1,s}$ is a local complete intersection over $\kappa(s)$.
	By \Cref{thm:lci} and \Cref{sec:prelim_lci}, the same holds for $Y_{2,s}$.
	As $f_2$ is flat and locally of finite presentation, \cite[\href{https://stacks.math.columbia.edu/tag/01UF}{Tag 01UF}]{stacks-project} implies $f_2$ is syntomic.
	The converse follows by interchanging $Y_1$ and $Y_2$.
\end{proof}

\bibliographystyle{alpha}
\bibliography{mainbib}

\end{document}